\documentclass[hidelinks,onefignum,onetabnum]{siamart220329}

\usepackage{amsfonts,upquote}
\usepackage{graphicx,verbatim}

\headers{The factor of 2 in rational approximation}{Trefethen}

\title{{The factor of 2 in rational approximation}%
\thanks{Submitted to the editors DATE.}}

\author{Lloyd N. Trefethen\thanks{School of Engineering and Applied Sciences,
Harvard University, Cambridge, MA 02138, USA}
(\email{trefethen@seas.harvard.edu})}

\def\complex{{\mathbb{C}}}
\def\complexx{\hat\complex}
\def\Re{\hbox{\rm \kern .8pt Re\kern .6pt}}
\def\Im{\hbox{\rm \kern .8pt Im\kern .6pt}}
\def\Imm{\hbox{\scriptsize\rm \kern .5pt Im\kern .4pt}}
\def\half{{\textstyle{1\over 2}}}
\def\pput(#1,#2)#3{\noindent\smash{\raise#2pt\hbox to 0pt
   {\kern #1pt #3\hss}}\ignorespaces}

\begin{document}

\maketitle


\begin{abstract}
Gauss quadrature famously has twice the polynomial order of exactness of other
methods such as Newton--Cotes and Clenshaw--Curtis.  This paper
places this effect in a wider context of rational approximation in
numerous settings.  The ``factor of 2'' relates to whether a certain
degree $n$ rational approximant interpolates its target function
$n+1$ or $2n+1$ times in a region of interest, a difference that
typically doubles the number of digits of accuracy of approximation.
We illustrate this effect
for Pad\'e approximation, $L^\infty$ (minimax) best approximation
(including the Gonchar--Stahl $\rho^2$ theorem), $L^2$ best
approximation, Gauss and other interpolatory quadratures, periodic
trapezoidal quadrature, and AAA-least squares solution of Laplace,
Poisson, Stokes, and Helmholtz PDE\kern .3pt s in the plane.
Further applications are also mentioned. The factor of 2 is related to the
notion of balayage in potential theory.

\end{abstract}

\begin{keywords}
rational approximation, Pad\'e approximation, AAA algorithm, numerical balayage,
Laplace equation
\end{keywords}

\begin{MSCcodes}
41A20, 65D15, 30E10
\end{MSCcodes}

\section{\label{intro}Introduction}
Suppose we want to interpolate function values $f_0,\dots,f_n\in\complex$
at $n+1$ points $z_0,\dots,z_n\in\complex$ by a degree $n$ rational function
with poles at prescribed points $\pi_1,\dots,\pi_n\in\complex$, that is,
\begin{equation}
r(z_j) = f(z_j), \quad 0 \le j \le n,
\label{interp}
\end{equation}
with
\begin{equation}
r(z) = a_0 + \sum_{k=1}^n {a_k\over z-\pi_k}.
\label{ratfun}
\end{equation}
It is well known that such an interpolant exists and is unique.
If the poles are specially chosen, however, it is often possible
to interpolate not just $n+1$ but $2n+1$ data values $f_0,\dots,
f_{2n}$, and this has consequences for numerical algorithms,
including the well-known phenomenon of the doubled order of
accuracy of Gauss quadrature.  This is the subject of this paper.
Another important application will be to the AAA-least squares
method for solving Laplace, Poisson, Stokes, and Helmholtz problems
in the plane.

Let us pin down some details in (\ref{interp})--(\ref{ratfun}).
First, the interpolation points $z_j\in\complex$ are assumed
to be distinct from the poles $\pi_k\in\complex$.  Equations
(\ref{interp})--(\ref{ratfun}) have been written on the assumption
that the $z_j$ are all distinct and likewise the $\pi_k$ are all
distinct, but in fact, nothing essential changes if confluent
poles and/or interpolation points are permitted.  For example,
double interpolation at $z=z_j$ means that both $r(z_j)$ and
$r'(z_j)$ take prescribed values, and higher-order poles can be
allowed by replacing (\ref{ratfun}) by a more general partial
fractions expansion.  It is also possible for one or more of the
poles to lie at $z=\infty$, so that we have $\pi_k\in\complexx =
\complex\cup\{\infty\}$, in which case (\ref{ratfun}) is modified
by the addition of a polynomial term of the appropriate degree.
If all the poles are at $\infty$, rational interpolation
reduces to polynomial interpolation.  Alternatively, one or
more of the interpolation points may lie at $z=\infty$, giving
$z_j\in\complexx$, and Gauss quadrature is an example where {\em
all\/} the interpolation points are at $\infty$.  In every case,
unique interpolants are guaranteed as a matter of linear algebra.
The formulas change when there are confluent points or points at
$\infty$, but the essential behavior does not.  Such matters go
back to Walsh~\cite{walsh} (with origins further
back in the work of Cauchy, Jacobi, Pad\'e and
others in the 19th century), and for a systematic presentation of all
the possibilities, see~\cite{muhl}.\footnote{M\"uhlbach \cite{muhl}
speaks of rational functions as ``generalized polynomials.''  This is
a kind of a dual to a usage that appeared in some 19\kern .3pt th
century French and German literature, starting perhaps with Gauss,
in which a polynomial was called an ``entire rational function''
(fonction rationnelle enti\'ere, ganze rationale Funktion).}

When rational functions are used in numerical practice, however,
often more interpolation conditions may be satisfied: generically
$2n+1$ instead of $n+1$.  This comes about because the poles $\pi_k$
are specially chosen.  In particular this distinction arises in
the following problems:

\medskip

\begin{itemize}
\item Pad\'e approximation
\item $L^\infty$ (= minimax) best approximation
\item $L^2$ best approximation
\item AAA near-best approximation
\item Gauss and other interpolatory quadratures
\item periodic trapezoidal quadrature
\item AAA-least squares (AAALS) solution of PDE\kern .3pt s
\end{itemize}

\medskip

\noindent The purpose of this paper is to consider these
various situations from a unified point of view
and describe their mathematical connections
and consequences.  (Two more possible applications are
mentioned in the discussion section.)  The review aims to be at a
high level, readable by anyone with a serious interest in numerical
computation and a comfortable relationship with the complex plane.
References are given to more detailed treatments of several of the
topics, sometimes in papers currently in preparation.  Although this
subject has roots going back many years in some of the application
areas, there has not been a unifying treatment before.

Throughout this paper, we consider rational approximations of
degree $n\ge 0$.  A rational function $r$ is of degree $n$ if it can be written
as a quotient
\begin{equation}
r(z) = {p(z)\over q(z)},
\end{equation}
where $p$ and $q\ne 0$ are polynomials of degree $n$ (meaning
that the exact degree is $\le n$).  Depending on $f$ and $n$,
these polynomials may be uniquely determined up to a scalar
multiplicative factor, or they may have common zeros leading to
further nonuniqueness.  The form (\ref{ratfun}) applies whenever
the poles are distinct (i.e., simple) and finite.

The expression ``The factor of 2'' in the sense of this paper was
used earlier as the heading of section 7.5 of~\cite{jjiam}.
To see the factor of 2 in action, compare the spacings between
error contour lines on the two
sides of the green dots in Figures
\ref{padefig}, \ref{bestfig}, \ref{L2bestfig}, \ref{gaussfig}, and \ref{trapfig}.

\section{Pad\'e approximation}
One of the best-known applications of rational functions is
Pad\'e approximation, which is rational approximation
of a Taylor series at a point~\cite{bgm}.  Pad\'e approximants have been
used a good deal in condensed matter physics.
In the simplest case, suppose
$f$ is analytic in a neighborhood of $z=0$.  The degree $n$ Pad\'e
approximant to $f$ is the degree $n$ rational function $r$ 
that satisfies
\begin{equation}
f(z) - r(z) = O(z^{\max{}})
\end{equation}
as $z\to 0$, that is, which matches as many terms of the Taylor series of
$f$ as possible.
Here ``$O$'' is defined in the standard fashion as an
upper bound, so that the function $z^2$, for example,
is $O(z^2)$ as $z\to 0$ and also $O(z^1)$ and $O(z^0)$.
It is known that $r$ is unique and that in every case, 
\begin{equation}
f(z) - r(z) = O(z^{n+1}),
\label{padeworst}
\end{equation}
so that the Taylor series is matched at least through degree $n$.
This corresponds to interpolation in $n+1$ points as
in (\ref{interp})--(\ref{ratfun}), except
that the points are confluent at $z=0$.
The special property of Pad\'e approximation, however, is that generically
it interpolates not just $n+1$ but $2n+1$ times at
$z=0$:
\begin{equation}
f(z) - r(z) = O(z^{2n+1}).
\label{padegeneric}
\end{equation}
In the context of (\ref{interp})--(\ref{ratfun}), this is achieved
by placing the poles not at arbitrary points in $\complexx\backslash
\{0\}$ but at just the right set of $n$ points, which are uniquely
determined by $f$ and $n$.  It is this special fixing of the poles
that makes (\ref{padegeneric}) often possible.

Details of Pad\'e approximation can be worked out with linear
algebra~\cite{bgm,muhl,atap}.
When one writes down a system of equations
for coefficients of $p$ and $q$, the nonsingularity of the associated matrix
implies that it is always possible to find polynomials
$p$ and $q$, with $q$ not identically zero, such that
\begin{equation}
f(z) q(z) - p(z) = O(z^{2n+1}).
\label{padelinearized}
\end{equation}
The reason that lower order of $f(z) - p(z)/q(z)$ may occur as in
(\ref{padeworst}) is that it may happen that $p$ and $q$ share up
to $n$ zeros, and for each zero in common, one degree of matching
of the Taylor series may be lost.

\begin{figure}
\vskip -2pt

\begin{center}
\includegraphics[trim=10 65 20 8, clip, scale=.92]{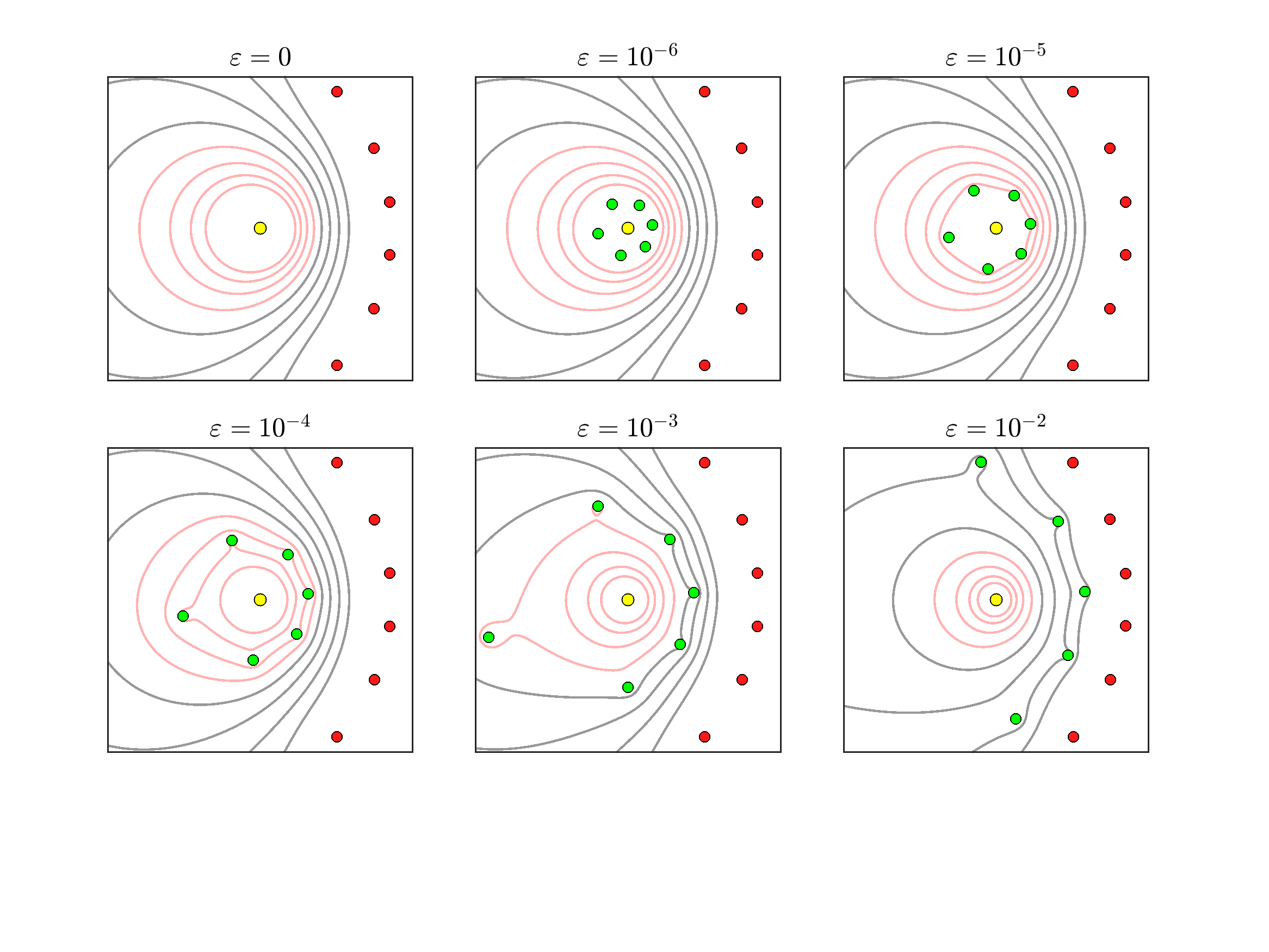}
\end{center}
\caption{\label{padefig}Poles (red) and interpolation points
(yellow and green) for the degree $n=6$ Pad\'e approximant to $f(z)
= e^z$ at $z=0$ and nearby rational approximations with perturbed poles.
From outside in, contour lines show $|r(z) - f(z)| = 10^{0}, \dots,
10^{-3}$ in gray and $10^{-4}, \dots, 10^{-7}$ in pink.  The first
image corresponds to the Pad\'e approximant itself, with $2n+1 =
13$ interpolation points at the origin.  In the remaining images,
the poles have been randomly perturbed by quantities on the order of
$\varepsilon = 10^{-6}, \dots, 10^{-2}$ and then in each case the
degree $n$ rational interpolant satisfying\/ $(\ref{padeworst})$
has been determined for the given poles.  This results in\/ $n$ of the
interpolation points moving a large distance away from the origin to an approximate
circle of radius scaling with $\varepsilon^{1/n}$, even though
the pole perturbations are too small to be visible to the eye.  The domain shown
in each image is the square $[-10,10\kern .3pt]\times[-10,10\kern
.3pt]$ in the complex plane.  A theme of this paper is that
perturbation of poles has little effect on accuracy in the region
outside the green dots, a phenomenon we call numerical
balayage, whereas inside the dots, the number of digits of accuracy is roughly
halved.}

\end{figure}

This much is algebra, but the topic of this paper is analysis.
We want to think of Pad\'e fractions not as algebraic objects,
but as approximations to $f$.  To explore this aspect, a natural
question to ask is what happens if the poles of $r$ are perturbed,
with the coefficients of $p$ adjusted so that (\ref{padeworst}) is
maintained.  As soon as a perturbation is introduced, $O(z^{2n+1})$
will fall instantly to $O(z^{n+1})$ (generically), but that doesn't
mean the approximation loses half its accuracy.  Figure \ref{padefig}
illustrates what actually happens for the case of degree $n=6$
approximation of $f(z) = e^z$ with pole perturbations of various
scales $\varepsilon$.  Here as in all our figures, red dots mark
poles $\pi_k$ and yellow and green dots mark interpolation points
$z_j$.  A yellow dot is an interpolation point that is determined a
priori, and in the case of Pad\'e or perturbed Pad\'e approximation,
there are $n+1$ of these at the origin.  A green dot is an ``extra''
interpolation point that depends on the data.  With no perturbation,
generically, (\ref{padegeneric}) tells us that there are $n$ of
these at the origin.  For nonzero small perturbations of scale
$\varepsilon$, there are $n$ of them approximately on a circle of
radius $O(\varepsilon^{1/n})$ about $z=0$.

Informally, I think of this paper as a study of ``green dots in
rational approximation.''

A key phenomenon to note in Figure~\ref{padefig} is that, outside the
region delimited by the green dots, the error contours don't change
much from panel to panel.  Indeed, the gray contours in the first
four images are almost indistinguishable to the eye.  The standard
tool of analysis of accuracy of rational approximations is based on
Hermite integrals and potential theory~\cite{saff,jjiam},
and in this setting this phenomenon can be interpreted
as an instance of {\em numerical balayage\/}~\cite{gust,tsuji}. The idea is that two
different charge distributions on a domain---interpolation points
become point charges in this theory---may generate almost exactly
the same potentials in the exterior.  The word ``numerical'' recognizes
that the potentials generated are not exactly the
same.  A rigorous explanation along
these lines will be presented in a forthcoming paper with Andrei
Mart\'inez-Finkelshtein~\cite{mft}.

\begin{figure}
\vskip -5pt
\begin{center}
\includegraphics[trim=10 19 20 28, clip, scale=.72]{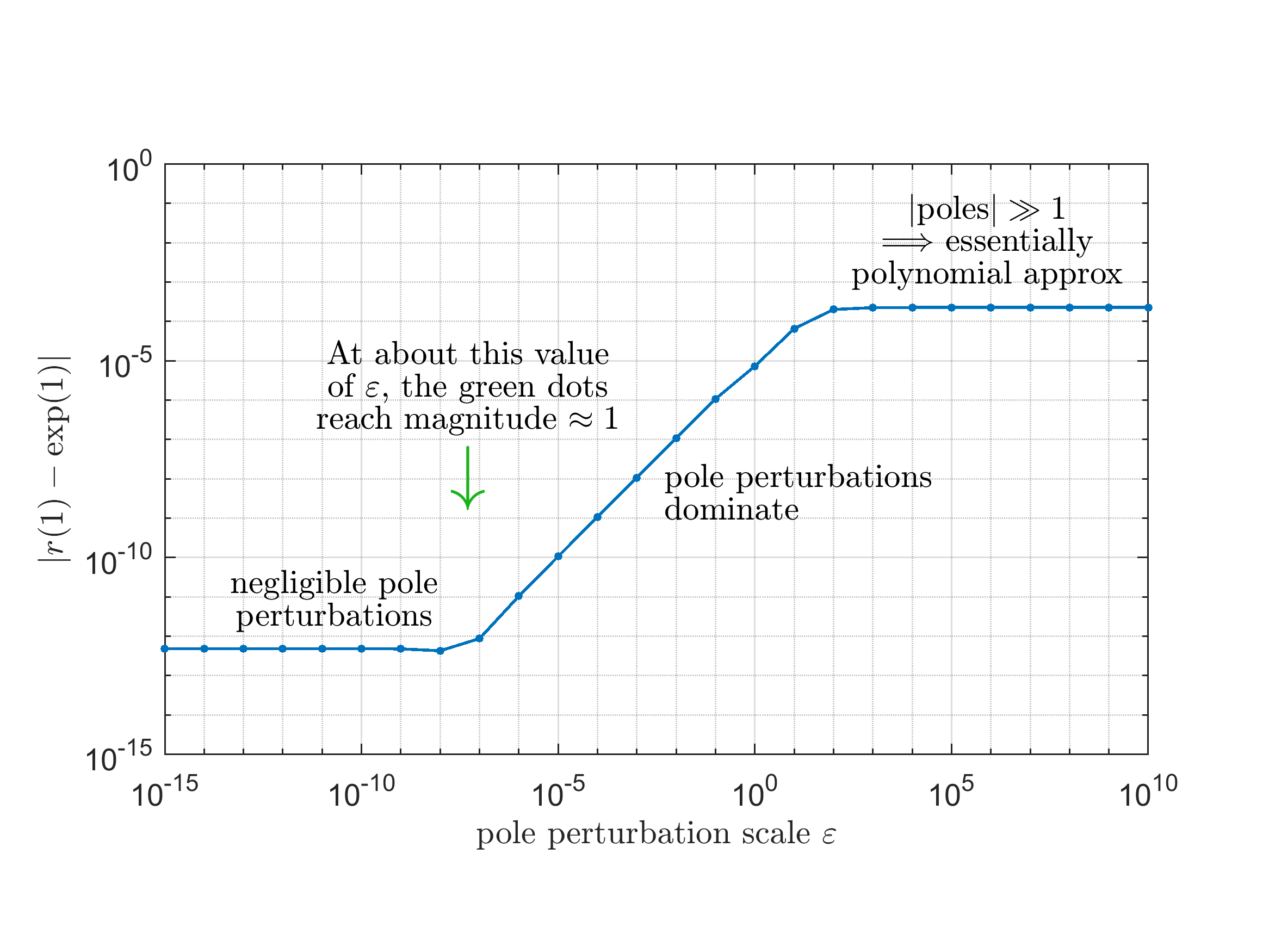}
\end{center}
\vskip -12pt

\caption{\label{padepertfig}Rational approximation error
$|\kern .4pt r(1)-\exp(1)|$ as a function of perturbation scale
$\varepsilon$ in Figure~$\ref{padefig}$.  Pole perturbations of
scale up to about $\varepsilon = 10^{-8}$ have negligible effect
on this measure of accuracy, but after that, the green dots move
beyond the sample point at $z=1$ and the error starts growing in
proportion to $\varepsilon$.  Eventually the poles grow large,
and the approximation saturates with essentially the degree $6$
Taylor polynomial, with error about $2\times 10^{-4}\approx 1/7\kern
.3pt !$.  See also Figure\/~$\ref{linplotsfig}$.}

\end{figure}

The dual observation to be made in Figure \ref{padefig} is that
inside the green dots, the loss of accuracy is very sharp.  One
might imagine that a rational approximation should have excellent
accuracy if its poles are in nearly the optimal locations and
its numerator is optimal for its poles.  In fact, the accuracy
degrades rapidly with the perturbation.  The loss of accuracy
as $\varepsilon$ increases is shown in Figure~\ref{padepertfig}
for the same problem of degree 6 Pad\'e approximation of $e^z$
as in Figure~\ref{padefig}.  The numbers are quite striking.
For example, perturbing the poles by just $10^{-3}$ reduces the
accuracy at $z=1$ by four orders of magnitude, from $10^{-12}$
to $10^{-8}$.  In view of such sensitivity, if we had to compute
Pad\'e approximants by iteratively adjusting their poles to find
an optimum, this might be difficult.  (See section~9.)

\section{\boldmath $L^\infty$ best approximation; the Gonchar--Stahl $\rho^2$ theorem}

We now turn to $L^\infty$ best approximation on a set $E\subseteq
\complex$, which in the approximation literature is also called
minimax or simply best approximation.  A well-known setting is
approximation of a real function on a real interval, in which case
a unique best approximation exists and is characterized by the
equioscillation condition~\cite{braess,atap}, which implies
that there are generically at least $2n+1$ points of interpolation in
the approximation interval.  For complex functions
and domains, best approximations still exist (assuming the domain
has no isolated points), but they need not be unique, and there
is no such useful characterization~\cite{thiran}.  Nevertheless,
in practice they can often be computed~\cite{aaaL}.

\begin{figure}
\vskip -2pt

\begin{center}
\includegraphics[trim=10 65 20 8, clip, scale=.92]{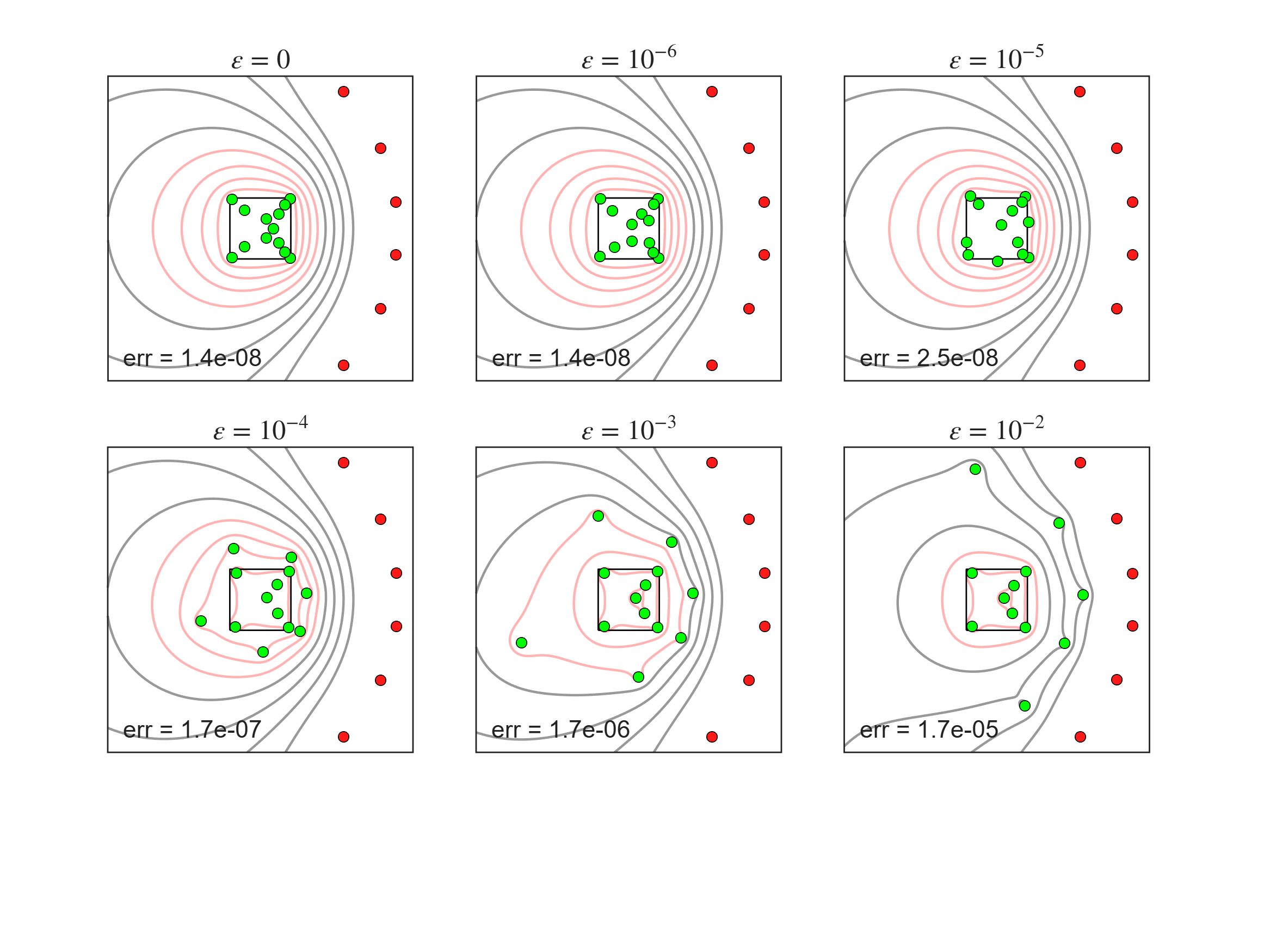}
\end{center}
\caption{\label{bestfig}Repetition of Figure~$\ref{padefig}$,
but for $L^\infty$ best approximation of\/ $e^z$ of degree $n=6$ on the square
$[-2,2\kern .3pt]\times [-2,2\kern .3pt]$ in the complex plane.
The dots and contours have the same meanings as before, and now there
are no yellow dots since none of the pole locations are determined
independently of the data.  For the unperturbed problem and for the
perturbation of scale $\varepsilon = 10^{-6}$, there are $2n+1 = 13$
interpolation points in the approximation domain and the errors on the square are
essentially the same.  With larger pole
perturbations, $6$ of the green dots pass outside the domain and
the number of digits of accuracy decreases steadily.  The poles
here (red dots) look much like those of Figure~$\ref{padefig}$,
but their magnitudes are about $4\%$ larger.}

\end{figure}

Figure~\ref{bestfig} presents an example chosen to echo
Figure~\ref{padefig}.  Again we have approximations to $e^z$
of degree $n=6$, the difference being that now we minimize
the $L^\infty$ norm of the error on the square $[-2,2\kern
.3pt]\times[-2,2\kern .3pt]$, as shown in the first panel.
The poles of the best approximation are computed (close
to those in Figure~\ref{padefig}, but not the same), and then these
are perturbed as before.  For each set of perturbed poles, numerator
coefficients are computed for $L^\infty$ optimality on the square,
a linear minimax problem.  The random pole perturbations in this
experiment are the same as in Figure~\ref{padefig}, which explains
why the outer green dots in the two figures lie in similar positions.

The most familiar, canonical domains for best rational approximations
are a disk, an interval, and a half-plane, but these have special
symmetry properties; see the remarks in section 8.\ \ That is why
we have chosen a square instead, to make the discussion more generic.

Comparing Figures \ref{padefig} and \ref{bestfig}, the first thing
one notes is their similarity.  There are $2n+1=13$ interpolation
points within the square in Figure~\ref{bestfig} for $\varepsilon=0$
and $10^{-6}$, but then, as $\varepsilon$ increases, 6 of the dots
move outside and the number of digits of accuracy is approximately halved.  The error
is $\|f-r\|\approx 1.4\times 10^{-8}$ in the first panel and
$\|f-r\|\approx 1.7\times 10^{-5}$ in the last.

Clearly Pad\'e and best approximation are mathematically related,
and indeed, it is known that under suitable assumptions,
best approximations converge to Pad\'e fractions as the
approximation domain shrinks to a point~\cite{shrinking,walsh}.
In terms of practical applications, however, the two cases are
very different, for computation of Pad\'e approximants is just
a matter of linear algebra, whereas best approximations require
nonlinear optimization, as discussed in section~9.

In the theoretical literature of rational $L^\infty$ approximation, the main
focus has been the behavior of best approximants rather than that
of ``near-best'' approximants such as may be more relevant in
numerical computation (section 5).  The factor of 2 appears
in the {\em Gonchar--Stahl $\rho^2$ theorem}~\cite{rakh}, which
is derived by analyzing asymptotic
convergence rates of best approximations as $n\to\infty$ via potential theory.
We will not give technical details, but summarize the result by saying that
for best rational approximations $r_n^*$ of an analytic function $f$
on a compact continuum $E\subset \complex$ with connected complement, it can be shown that 
\begin{equation}
\limsup_{n\to\infty} \|f-r_n^*\|_E^{1/n} \le \rho(f,E),
\label{liminf}
\end{equation}
where $\rho(f,E)$ is the {\em extremal modulus\/} for $f$ and $E$, a number
derived from potential theory~\cite{rakh,saff,safft}.
Yet often one actually has convergence at twice this rate,
\begin{equation}
\lim_{n\to\infty} \|f-r_n^*\|_E^{1/n} = \rho(f,E)^2.
\label{liminf2}
\end{equation}
It was conjectured by Gonchar in the 1970\kern .5pt s, and
eventually proved by Stahl and others, that (\ref{liminf2}) holds
for a wide class of functions $f$, namely any function that can
be analytically continued along paths in $\complex$ that avoid a
fixed set $S$ of capacity~$0$.  This means multivalued functions
that are analytic in $\complex$ apart from isolated singularities
and algebraic branch points.  In well-studied special cases,
such as approximation of Markov functions, it is
known that the number of
interpolation points scales with $2n$, not just $n$, but it does not
appear that there is a general result to this effect~\cite[p.~5]{bsy2}.

\section{\boldmath $L^2$ best approximation}
In rational approximation theory, the $L^\infty$ norm has been
investigated more than the $L^2$ norm, but the $L^2$ norm is
of considerable interest in applied contexts related to signal
processing and reduced order modelling.  In these application areas,
the usual approximation domain for continuous-time modeling
is the right half-plane, which
for analytic target functions is almost equivalent to its boundary the
imaginary axis.
By a M\"obius transformation, this is almost equivalent
to approximation on the unit disk (actually its reciprocal) or its boundary the unit circle,
used in discrete-time modeling,
which is the standard setting for signal processing
engineers, who use the language of the Z-transform.
(These equivalences are exact in the $L^\infty$ norm, because of the
maximum principle, but not in the $L^2$ norm.  
The $L^2$ norms of this section are defined over boundary curves, not areas.)

Best $L^2$ approximations satisfy orthogonality
conditions, and on the imaginary axis or the unit circle, these
reduce to memorable interpolation properties going back to Aigrain
and Williams (1949), Erohin (1959),
Meier and Luenberger (1967), and Levin (1969)~\cite{levin}.  The interpolation property
on the disk is that a necessary and sufficient condition for a
degree~$n$ rational approximation $r$ to an analytic function $f$
to be a stationary point of the error $\|r-f\|_2^{}$ on the circle
is that $r$ should interpolate $f$ at $z=0$ and also interpolate~$f$
not just once but twice at each of the $n$ points in the disk
that are the reflections in the unit circle of the poles of $r$.
What lies behind the result is that orthogonality conditions
amount to weighted means of $r-f$ along the circle being zero,
and by the mean value theorem applied after suitable M\"obius
transformations, these reduce to the values $r(z)-f(z)$ being
zero at certain points~$z$.  This symmetry property of
$L^2$ best approximations is the basis of the numerical algorithms
IRKA and TF-IRKA~\cite{irka,irka0}, as well as their close relative MIRIAm~\cite{miriam},
which iteratively adjust poles until the double
interpolation condition is satisfied.  (IRKA and TF-IRKA were 
initially introduced for a half-plane and MIRIAm for a disk.)  For a discussion of
these matters with references and a numerical comparison of $L^2$ and
$L^\infty$ best rational approximation on the disk, see~\cite{L2}.
Figures are presented in \cite{L2} comparing interpolation points
and error curves for $L^2$ and $L^\infty$ best approximations on
the disk for various functions $f$.

\begin{figure}
\vskip -2pt

\begin{center}
\includegraphics[trim=10 65 20 8, clip, scale=.92]{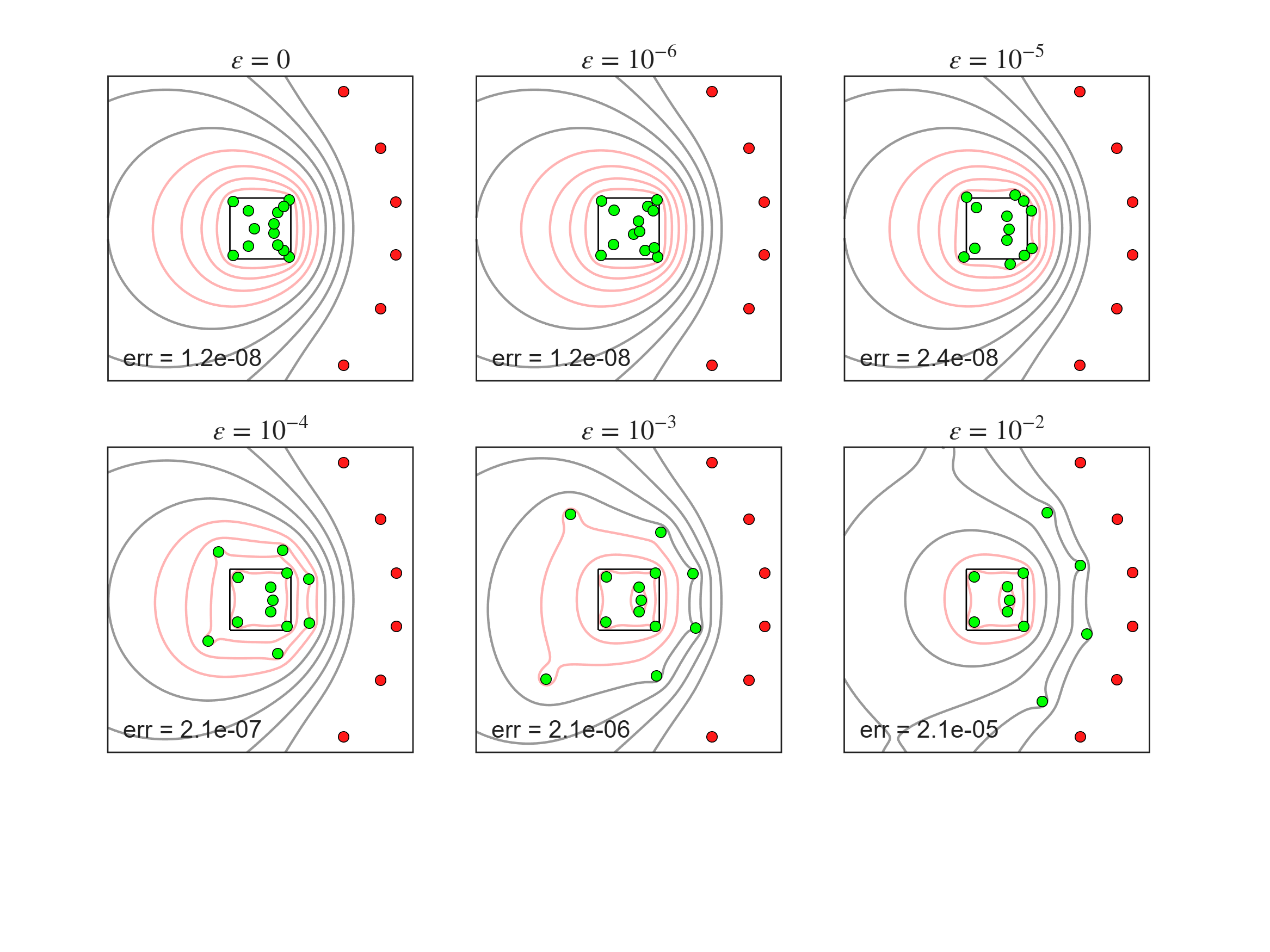}
\end{center}
\caption{\label{L2bestfig}Repetition of Figure\/~$\ref{bestfig}$
for\/ $L^2$ instead of $L^\infty$ best approximation, with the {\tt err}
measure defined as the root-mean-square error over the square.
The change of norm makes little difference.  Again the accuracy falls
sharply when the perturbation becomes large
enough that some of the green dots move outside the approximation domain.}
\end{figure}

On domains other than a disk or a half-plane, however, $L^2$
approximation does not reduce to symmetry conditions,
and IRKA/TF-IRKA/MIRIAm are not applicable.  Figure~\ref{L2bestfig} illustrates the
situation for the same problem as in Figure~\ref{bestfig}, that
is, degree~$6$ approximation of $e^z$ on the square $[-2,2\kern
.3pt]\times[-2,2\kern .3pt]$.  So far as we are aware, the first
panel of this figure may represent the first numerical example ever
reported of a best $L^2$ rational approximation on a domain other
than a disk or half-plane.  See section~9.

Comparing Figures~\ref{bestfig} and \ref{L2bestfig}, the first thing
one notes is that they are very similar.  Despite their technical
differences, $L^\infty$ and $L^2$ rational approximation are
often not much different in practice.  This view is expressed
in the final sentence of~\cite{L2}, and see also Figure~\ref{linplotsfig}.

In the last section we discussed the Gonchar--Stahl
$\rho^2$ theorem, which asserts that best $L^\infty$ rational
approximations of many functions benefit from the ``factor of 2.''
As Figure~\ref{L2bestfig} would lead one to expect, the same applies
for best $L^2$ approximants; see Theorem 5 of \cite{bsy} and also~\cite{bsy2}.

\section{AAA near-best approximation}
The last three sections have focussed on the behavior of rational
approximations when their poles are perturbed from their optimal
values, and the reader may be uncertain why this is important.
The reason is that when rational approximations are applied
computationally, they are usually not optimal.  Usually we
are in a ``near-best'' rather than best regime, and an aim of this
paper is to increase our understanding of what happens there.

Specifically, the AAA algorithm has proved remarkably effective
since its introduction in 2018~\cite{aaa,acta}, producing near-best
approximations rapidly in thousands of applications, though the
reasons for its success are not fully understood.  A rule of thumb
is that typically, AAA delivers approximations whose $L^\infty$
errors are within a factor of 10 of optimal for the given degree.
In this short section we shed some light on this by
illustrating that sometimes, at least, AAA approximants have $2n+1$
interpolation points on the approximation domain.  According to the
idea of numerical balayage, as illustrated in the previous figures
of this paper, when there are $2n+1$ interpolation points, we can
expect the accuracy to be nearly optimal.

\begin{figure}
\vskip -2pt

\begin{center}
\includegraphics[trim=10 65 20 8, clip, scale=.92]{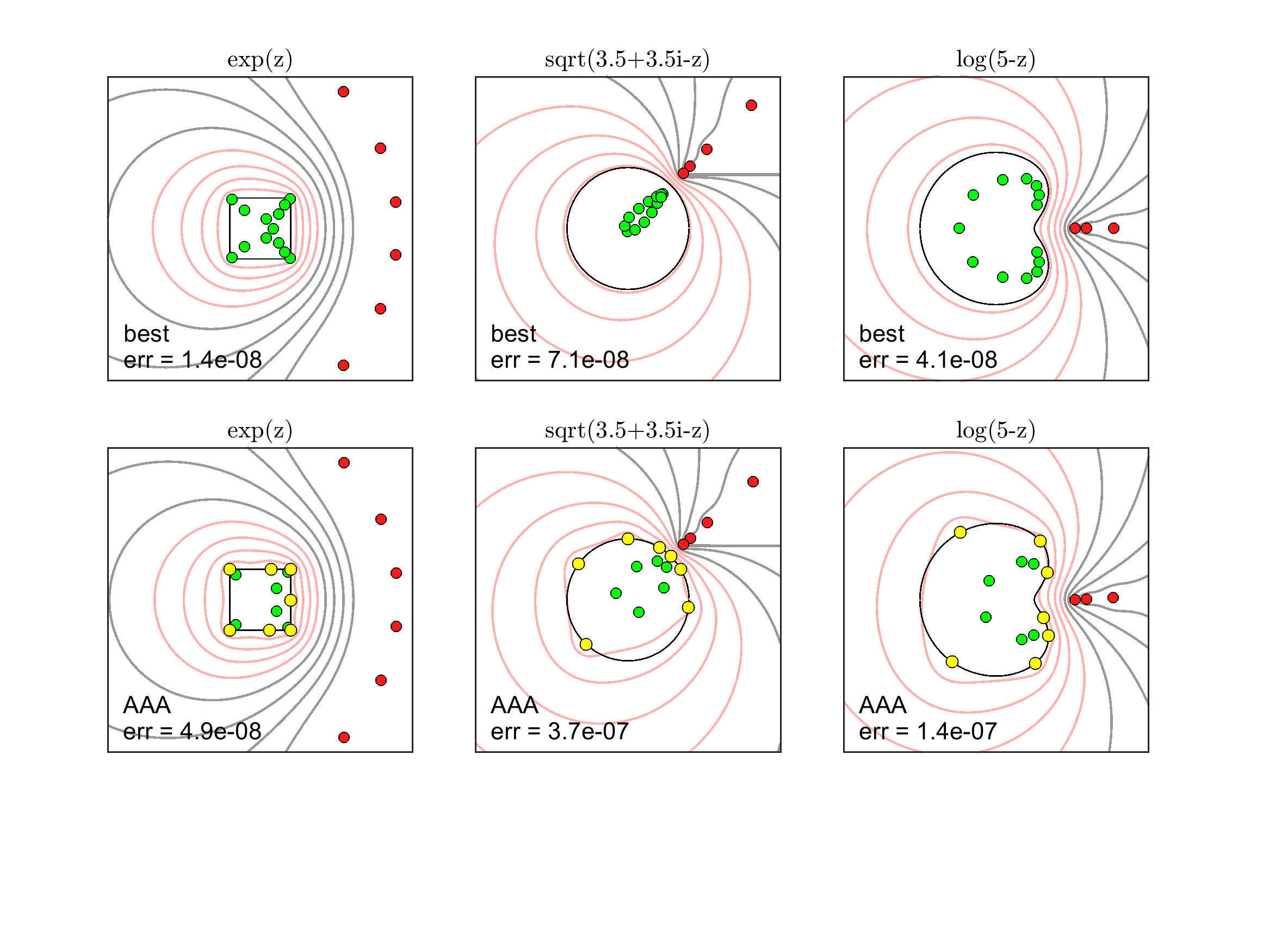}
\end{center}
\caption{\label{aaafig}Degree\/ $n=6$ best $L^\infty$ and near-best AAA approximations
to three analytic functions on three domains (top and bottom rows, respectively).
In each of the images in the second row there are $n+1$ AAA support points where the
AAA approximant interpolates its target (yellow dots) and also $n$ additional points
of interpolation in the domain.  This behavior happens often with AAA approximation, though
not always.}
\end{figure}

Three examples are shown in Figure \ref{aaafig}.
For simplicity we retain the same degree $n=6$,
plotting domain $[-10,10]\times [-10,10]$, and pink and gray contour levels
as in earlier figures, and choose domains and functions so that
the approximation accuracy is at about the $10^{-7}$ level.
The three columns of Figure~\ref{aaafig} correspond to
$f(z) = e^z$ on the square $[-2,2\kern .3pt]\times [-2,2\kern .3pt]$ as before,
$f(z) = \sqrt{3.5+3.5i-z}$ on the circle $|z|=3$, and
$\log(5-z)$ on a nonconvex region.   Similar plots, though with contours
representing isopotential lines rather than errors, were presented in
section 12 of \cite{acta}.

Each panel in the AAA row of the figure reveals $2n+1$ interpolation points: $n+1$ yellow dots on
the boundary and $n$ green dots in the interior.  The yellow dots are
the {\em support points\/} of the AAA barycentric representation
of $r$, chosen greedily in the course of the iteration, where
interpolation is guaranteed.  The green dots are additional points
where interpolation has also occurred as a consequence of the 
linearized least-squares half of the AAA iteration.  The dots in the upper row are
not in the same places as those in the lower row, but their numbers
are the same, and by comparing the first row of images with the
second, we can see that AAA has placed the poles nearly optimally.
As mentioned earlier, it has achieved this not by optimizing poles
directly, but by approximately minimizing the error norm in a greedy
iteration.  The accuracy of the poles is just a by-product.

Not every AAA experiment works out as cleanly as these three, with
exactly~$n$ green dots in the interior of the approximation domain,
but such behavior is quite common.

\section{Gauss and other interpolatory quadratures}
\begin{figure}
\begin{center}
\includegraphics[trim=0 0 0 0, clip, scale=.30]{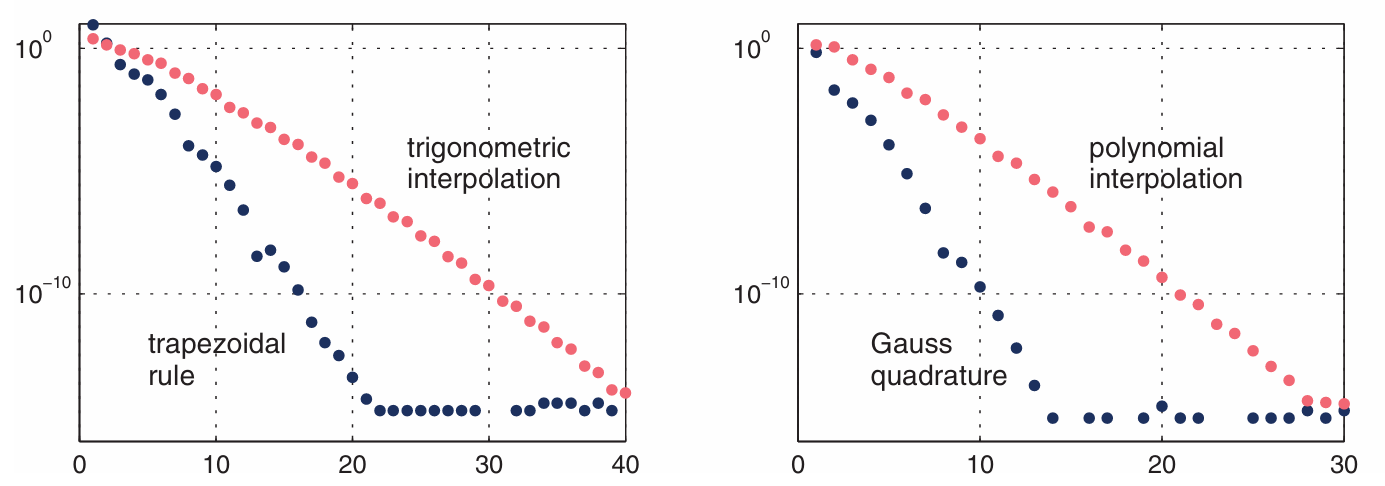}
\end{center}
\vskip -6pt 

\caption{\label{gausstrapfig} Reproduction of Figure\/~$8.1$ of\/ {\rm \cite{trapref}},
showing the factor of\/ $2$ effect for typical analytic integrands
in two variants of numerical quadrature.  Each curve shows
errors as functions of the number of nodes.  The accuracy of the quadrature
formulas is approximately the square of that of the underlying interpolants.}
\end{figure}

The factor of 2 effect in numerical quadrature was discussed,
though without a broader rational
approximation perspective, in the survey~\cite{trapref} of the exponentially convergent
trapezoidal rule.  Figure~\ref{gausstrapfig} reproduces an image from
that paper showing how quadrature errors decrease twice as fast as interpolation
errors in both Gauss quadrature (this section) and periodic trapezoidal
rule quadrature (next section) for a pair of example analytic functions.  
Section 8 of~\cite{trapref} gives an explanation of this effect
in terms of aliasing.

For the link to rational functions, we note that
Gauss's original derivation of Gauss (--Legendre)
quadrature was based on rational approximation,
though he did not use this language~\cite{gauss}.  Given an integer $n\ge 1$, he implicitly
defined $r(s)$ to be the degree $n$ Pad\'e approximant at $s=\infty$ of the function
\begin{equation}
C(s) = \log\kern -1.5pt\left( {s+1\over s-1}\right).
\label{ctrans}
\end{equation}
The function $r(s)$ has $n$ simple poles $\{x_k\}$ in $(-1,1)$ and is zero
at $s=\infty$, so we can write it as
\begin{equation}
r(s) = \sum_{k=1}^n {w_k\over s-x_k}.
\label{quadapprox}
\end{equation}
The poles $\{x_k\}$ and residues $\{w_k\}$ are the nodes and the
weights of the Gauss quadrature formula,
\begin{equation}
I_n(f) = \sum_{k=1}^n w_k f(x_k),
\label{quadform}
\end{equation}
which approximates the exact integral
\begin{equation}
I(f) = \int_{-1}^1 f(x) \kern 1pt dx.
\label{exactint}
\end{equation}
The degree of matching of the Pad\'e approximant
is the generic value from section 2,
\begin{equation}
r(s) - C(s) = O(s^{-2n-1})
\label{gaussmatch}
\end{equation}
as $s\to\infty$,
and from here it can be shown by a Cauchy integral that the quadrature
formula (\ref{quadform}) is exact whenever $f$ is a polynomial of degree $2n-1$.

Combining this description of Gauss quadrature with the opening
paragraph of this paper, we see that other choices of nodes $x_k$
in (\ref{quadform}) can also be interpreted as defining rational approximations
(\ref{quadapprox}) to $C(s)$, so long as the weights are those of an {\em interpolatory\/}
quadrature formula, that is, one that is exact for polynomials of degree $n-1$.
Two famous examples are 
equispaced nodes for Newton--Cotes quadrature and Chebyshev points
for Clenshaw--Curtis quadrature.  For either of these formulas we can still
uniquely pick weights, as in
(\ref{padeworst}), such that
\begin{equation}
r(s) - C(s) = O(s^{-n-1}).
\label{polymatch}
\end{equation}
This ensures that the formula is exact if $f$ is a polynomial of
degree $n-1$.  All these observations are reviewed and generalized
in~\cite{horning}, where $C(s)$ is identified as $2\pi i$ times
the Cauchy transform of the constant weight function $w(1)=1$ on $[-1,1]$.
\begin{figure}
\vskip -2pt

\begin{center}
\includegraphics[trim=20 185 30 8, clip, scale=.99]{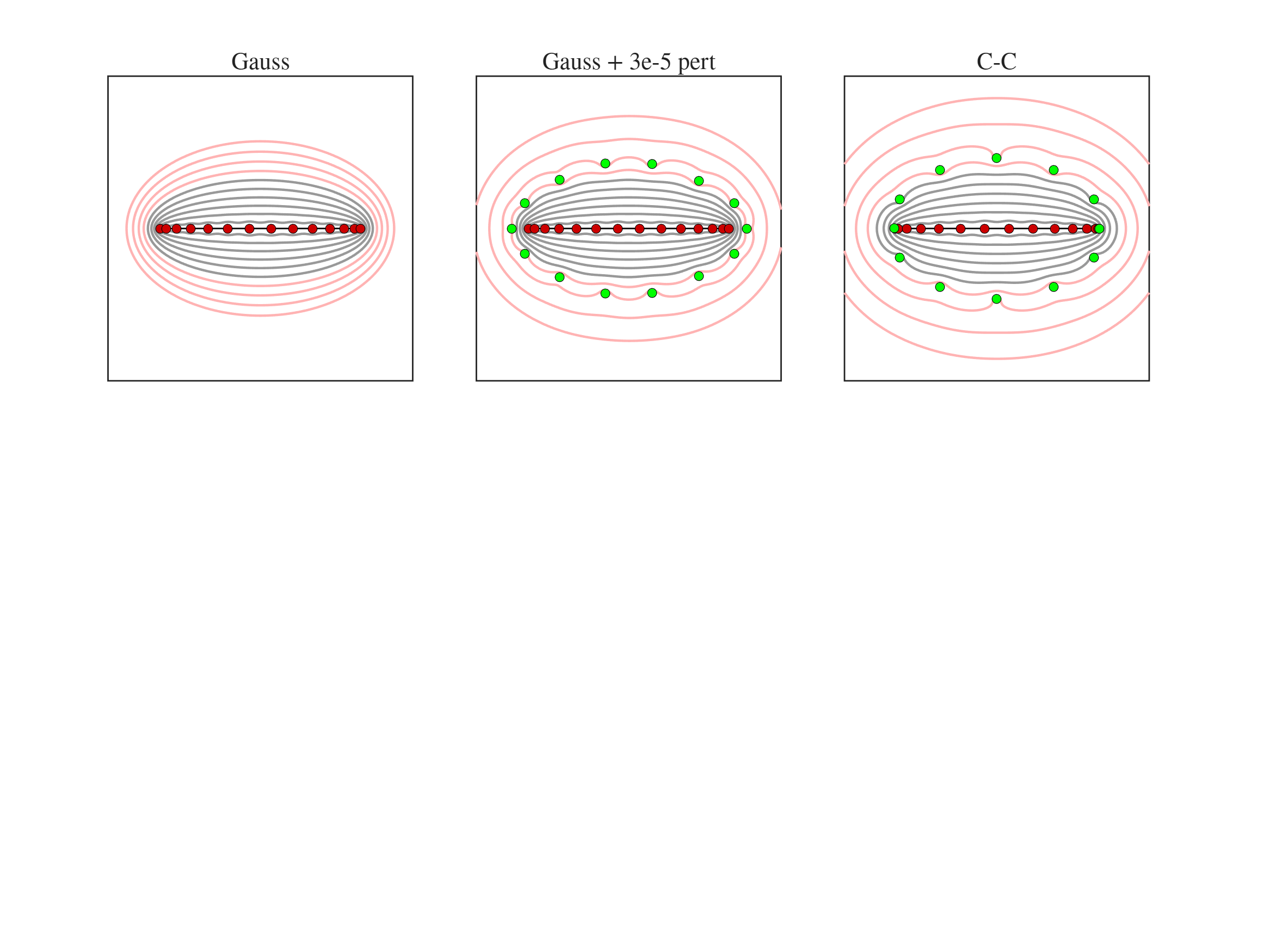}
\end{center}
\vskip -7pt 

\caption{\label{gaussfig}Three ``Takahasi--Mori plots''\/ {\rm \cite{tmori}} of interpolatory
quadrature formulas on $[-1,1]$ with $n=14$ nodes compared as rational approximations
$r(s)\approx C(s)$ in the style of Figures $\ref{padefig}$, $\ref{bestfig}$,
and $\ref{L2bestfig}$ on the domain $[-1.5,1.5\kern .2pt]\times [-1.5,1.5\kern .2pt]$.
The pink contours
$|r(s)-C(s)|$ show levels $10^{-9},\dots, 10^{-6}$ and the gray ones 
$10^{-5},\dots, 10^{0}$.
Note that in contrast to the earlier figures,
the pink contours are now outside the gray ones, since $s=\infty$ is
the point of approximation.
Left, Gauss quadrature.  Center, the quadrature
formula obtained after perturbing the Gauss nodes randomly
on the scale $\varepsilon=3\times 10^{-5}$.
Right, Clenshaw--Curtis.}
\end{figure}

\begin{figure}
\vskip 5pt

\begin{center}
\includegraphics[clip, scale=.26]{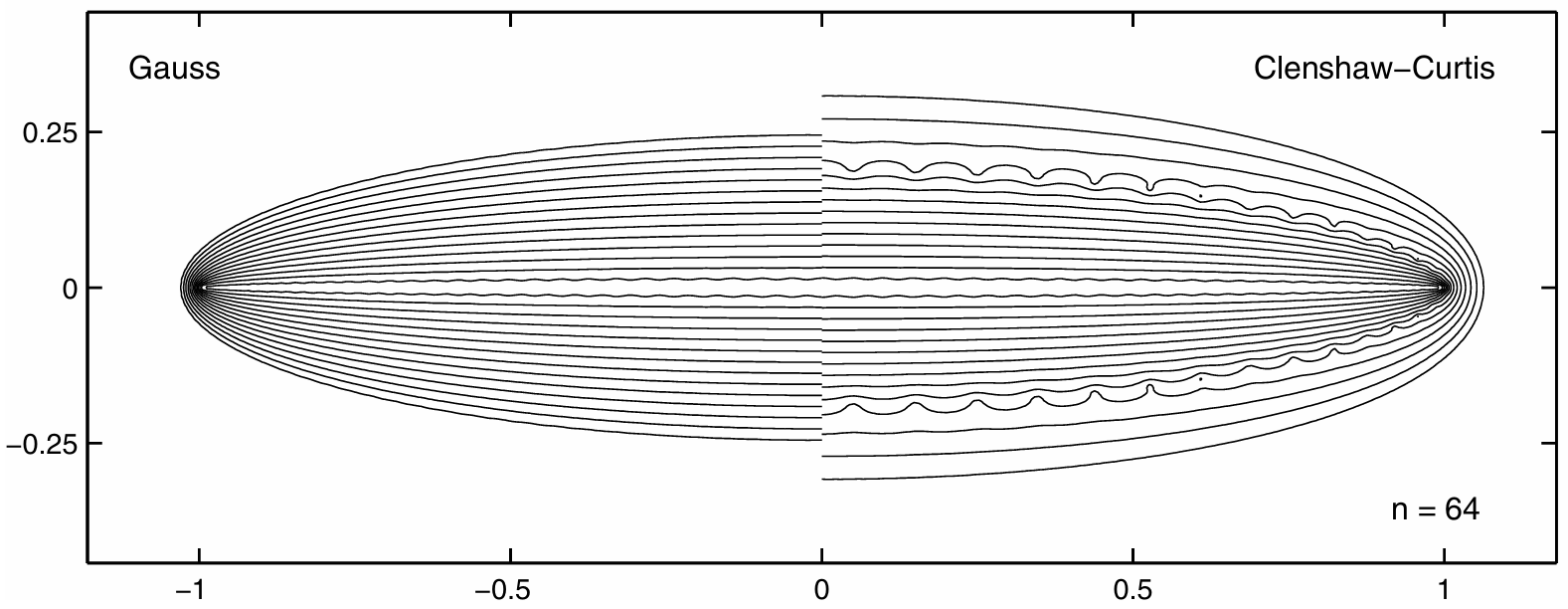}
\end{center}
\vskip -5pt

\caption{\label{doublefig} Reproduction of Figure\/ $5$ of\/ {\rm\cite{gausscc}}, showing
contours $|r(s)-C(s)|= 10^{-13},\dots,10^0$, from outside in,
for $64$-point Gauss and Clenshaw--Curtis quadrature (\kern .7pt left
and right, respectively).  The scallops
on the right are caused by interpolation points, as in the green dots of Figure~$\ref{gaussfig}$.
The similarity of the contours in the inner region is an example of numerical
balayage, and its practical effect, 
as discussed in {\rm \cite{gausscc,kinkref,xiang}}, is that Clenshaw--Curtis is about as 
accurate as Gauss except for integrands analytic in a wide region around $[-1,1]$.}
\end{figure}

Equations (\ref{ctrans})--(\ref{polymatch}) tell us that polynomial
quadratures can be regarded as perturbations of Gauss quadrature
in exactly the sense of section 2: the poles are not quite those
of Pad\'e approximation, and the weights are adjusted accordingly.
Figure~\ref{gaussfig} looks at the matter from the point of view,
plotting poles, interpolation points, and error contours in the
style of Figures \ref{padefig}, \ref{bestfig}, and \ref{L2bestfig}
for quadrature on $[-1,1]$ with $n=14$.  The three panels correspond
to Gauss approximation itself, a random perturbation of the Gauss
nodes of scale $3\times 10^{-5}$, and Clenshaw--Curtis quadrature
(whose root-mean-square amplitude as a pole perturbation from Gauss
is about $0.04$).

Let us comment on four features of Figure~\ref{gaussfig}.  First,
the gray contours (larger approximation errors) now lie inside
the pink ones (smaller errors), rather than the other way around.
This is because the Pad\'e approximant is centered at $s=\infty$.

Second, the balayage effect is again plainly apparent.  The gray
contours, which lie outside the green dots with respect to 
$s=\infty$, look much the same in all three panels.  The pink
contours, on the other hand, double their spacing as the
green dots move across them.

Third, the middle and right panels look similar, though
with $n=14$ green dots in the middle panel and only $n-2=12$ in the
right panel.
(This difference is explained in forthcoming
work by Horning and Zavalani~\cite{hz}, which also discusses
the relationship of green dots to positive or negative quadrature weights.)
It would appear that at least some of the properties
of Clenshaw--Curtis quadrature, rather than being specific to its
precise construction, can be regarded as resulting from it being
a perturbation of Gauss quadrature.

Finally there is the practical implication of the gray
curves near $[-1,1]$ changing so little with the switch from
Gauss to Clenshaw--Curtis.  {\em If the integrand $f$ is not
analytic, or analytic in only a small neighborhood of $[-1,1]$,
then Clenshaw--Curtis quadrature will approximately match Gauss
quadrature in accuracy.} This effect was noted by Clenshaw and Curtis
themselves in 1960~\cite{cc} and discussed again by O'Hara and Smith
in 1968~\cite{OHS}, but then largely forgotten until it became well
known after the appearance of~\cite{gausscc}.  Figure~\ref{doublefig}
reproduces an image from that paper that looks just like the
comparison of the left and right panels of Figure~\ref{gaussfig}
with $n=14$ increased to~$64$, though this was written at a time
before details of the wider context of rational approximation and
balayage were understood.  For further analysis see~\cite{kinkref,xiang}.

\section{Periodic trapezoidal quadrature}
\begin{figure}
\vskip 5pt

\begin{center}
\includegraphics[clip, scale=.33]{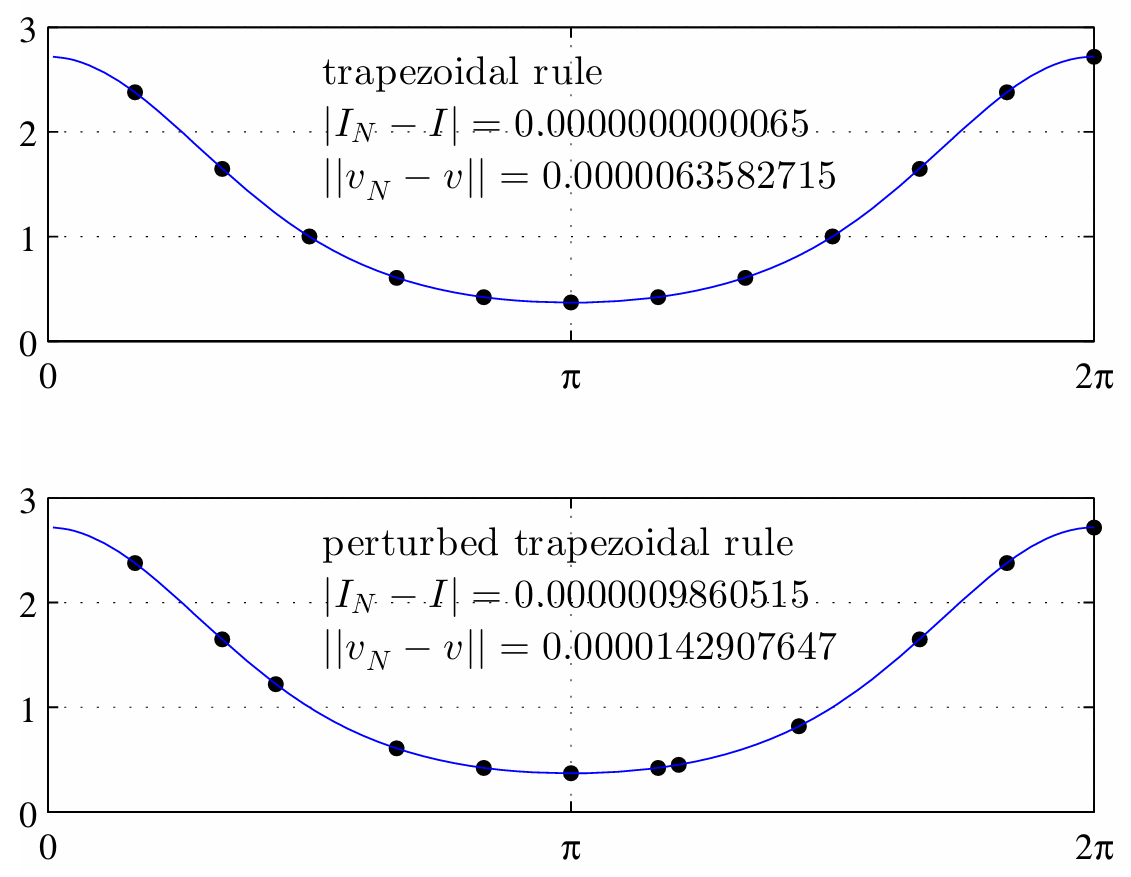}
\end{center}
\vskip -6pt
\caption{\label{twfig} Reproduction of Figure\/ $9.1$ of\/ {\rm\cite{trapref}}.
In the upper panel, the $2\pi$-periodic entire function $f(x)=\exp(\cos(x))$
is integrated over $[\kern .4pt 0,2\pi]$ by the equispaced trapezoidal rule.
The trigonometric interpolant implicitly involved has accuracy about $10^{-5}$,
but the quadrature accuracy is $10^{-11}$---the ``factor of\/ $2$.''
In the lower panel the quadrature nodes are greatly perturbed.  The interpolation
accuracy is still about $10^{-5}$, but the quadrature accuracy falls all the way to
$10^{-6}$.  Figure\/~$\ref{trapfig}$ explains this by showing how
green dots have crossed into the region of analyticity of the integrand.}
\end{figure}

An analogue of Gauss quadrature for periodic integrals is the
trapezoidal rule with equally spaced nodes, which also shows
rapid convergence and the factor of~2.\footnote{Going in the
other direction, one would have to say that the periodic
trapezoidal rule has two different analogues for nonperiodic
integrals on $[-1,1]$.  Gauss quadrature is analogous in that it
exhibits the factor of 2 property, whereas Clenshaw--Curtis is what
one obtains by the change of variables $x = \cos\theta$.}  This was
illustrated already in Figure~\ref{gausstrapfig}, based on the usual 
configuration of equispaced nodes.
If the nodes are sufficiently perturbed, the effect is lost,
as was shown in Figure 9.1
of \cite{trapref}, reproduced here in Figure~\ref{twfig}.
Curiously, this seems to have been the first occasion
when perturbed quadrature nodes were considered in the literature;
see also~\cite{austin}.
In the upper panel, the periodic trapezoidal rule with $n=12$ equally
spaced points has been applied to a periodic integral, and the factor of 2 is revealed in
the difference between interpolation accuracy $6\times 10^{-6}$
and quadrature accuracy $7\times 10^{-12}$.  In the lower panel,
the nodes have been perturbed by distances of
order $10^{-1}$.  The accuracy of interpolation does not change
greatly, worsening only to $1.4\times 10^{-6}$, but the accuracy
of quadrature based on integrating the interpolant falls all the
way to $1.0\times 10^{-6}$.

Traditionally, this effect would be explained by the breakdown of orthogonality
and aliasing when the nodes are perturbed~\cite{trapref}.
For the present discussion, we interpret it in terms of 
rational approximations---or rather, meromorphic approximations, since 
we are now dealing with periodic functions and periodic sets of quadrature nodes.
It doesn't appear that periodic quadrature formulas analogous to (\ref{ctrans})--(\ref{polymatch})
for the nonperiodic case
have been worked out before, so here they are.  The target function, $2\pi i$ times
the Cauchy transform (see Table 13.2 of~\cite{trapref}), is
\begin{equation}
C(s) = -\pi i \kern 2.5pt \hbox{sign}(\Im(s)),
\label{trapctrans}
\end{equation}
and the quadrature approximation is
\begin{equation}
r(s) = \sum_{k=1}^n \kern 1pt {w_k\over 2 \tan(\half(s-x_k))},
\label{trapquadapprox}
\end{equation}
with weights $w_k$
defined by maximal order interpolation at $\Im(s) = \pm \infty$.
This corresponds to the quadrature formula
\begin{equation}
I_n(f) = \sum_{k=1}^n w_k f(x_k),
\label{trapquadform}
\end{equation}
which is an approximation to
\begin{equation}
I(f) = \int_{0}^{2\pi} \kern -2pt f(x) \kern 1pt dx.
\label{trapexactint}
\end{equation}
If the nodes are equispaced, the approximation is $r(s) = \pi \cot(ns/2)$
(Table 13.1 of \cite{trapref}), matching the target
through exponential order $n$, with
\begin{equation}
r(s) - C(s) = O(e^{-n |\Imm(s)|})
\label{trapmatch}
\end{equation}
as $|\kern -.7pt\Im(s)|\to \infty$.
For other choices of nodes, this falls by a factor of~2 to
\begin{equation}
r(s) - C(s) = O(e^{-{1\over 2}n |\Imm(s)|}).
\label{trigpolymatch}
\end{equation}

\begin{figure}
\begin{center}
\includegraphics[trim=55 10 35 0, clip, scale=1.04]{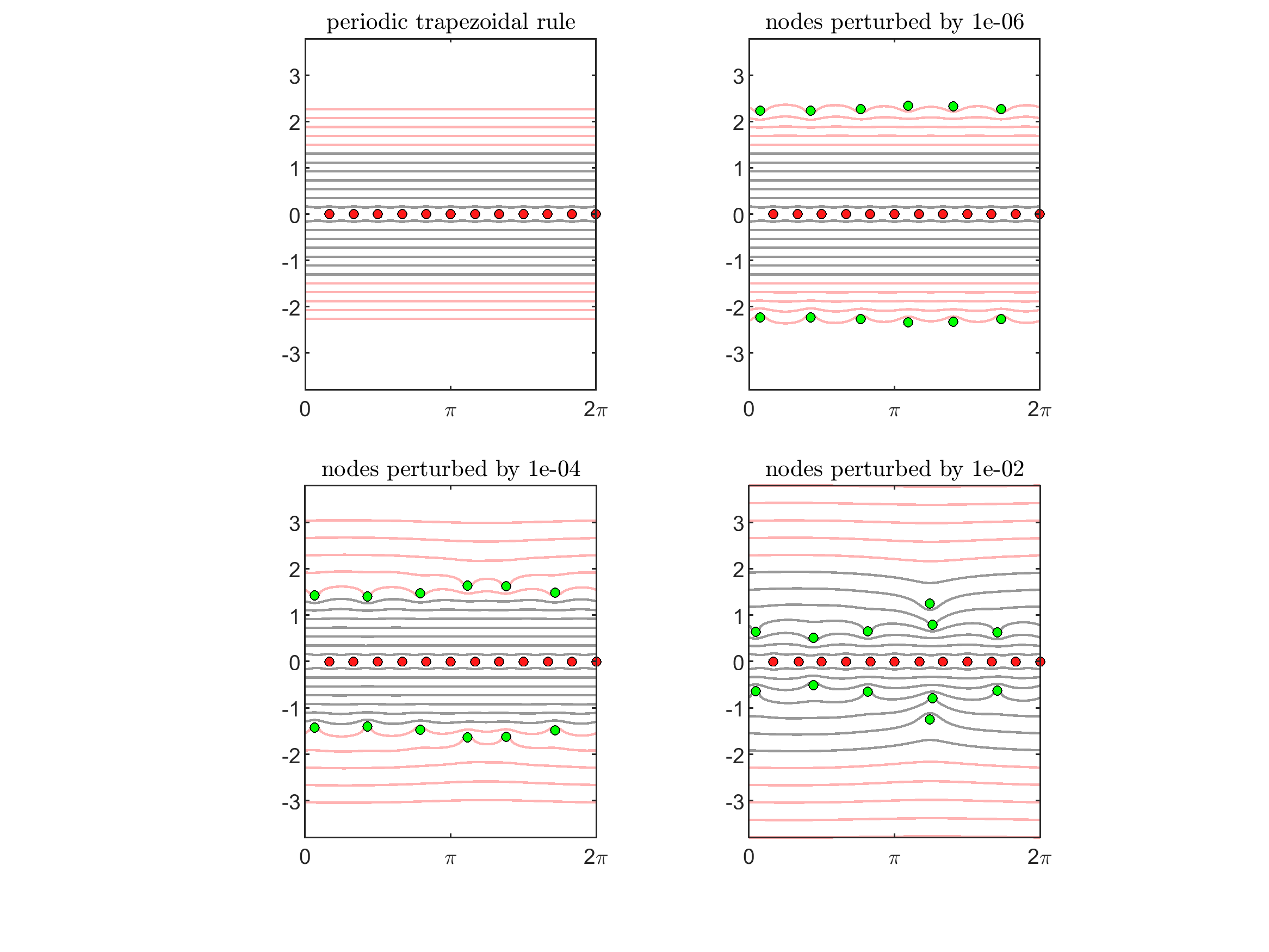}
\end{center}
\vskip -19pt 

\caption{\label{trapfig}Analogue of Figure\/~$\ref{gaussfig}$ for periodic
quadrature based on trigonometric interpolation with $n=12$ nodes in $(0,2\pi]$.  
The pink contours
$|r(s)-C(s)|$ show levels $10^{-11},\dots, 10^{-7}$ and the gray ones 
$10^{-6},\dots, 10^{0}$.  With equispaced nodes, in the first panel,
there are $2n$ interpolation points of the meromorphic approximation with
$0 < \Re (s) \le 2\pi$ at $\Im(s) = \infty$, but when
the nodes are perturbed, $n$ of these move in from $\infty$
toward the real axis---$n/2$ in the upper half-strip
and $n/2$ in the lower half-strip.  In this illustration of numerical balayage in
a periodic context, as always, the contours hardly change
until the green dots pass through them.}
\end{figure}

Figure~\ref{trapfig}, the trapezoidal rule equivalent of Figure~\ref{gaussfig}
for Gauss quadrature, illustrates how these formulas play out as the nodes are
perturbed from equispaced.
Three of the four observations of the last section apply again here, the missing one being
Clenshaw--Curtis.  First, since
$r(s)$ interpolates $C(s)$ at $\Im(s) = \pm \infty$, the gray contours lie inside
the pink ones, closer to the interval of integration.  Second, we see numerical balayage,
with the gray contours hardly changing until the last panel.  
Finally, these configurations have the practical implication that perturbed
equispaced trigonometric quadrature will behave much like the unperturbed formula
for integrands that are nonanalytic, or analytic in only a small neighborhood
of $[\kern .3pt 0,2\pi]$.  The reason for the strong factor of 2 effect in
Figure~\ref{twfig} is that the integrand there, $\exp(\cos(x))$, is
an entire function.

\section{AAA-least squares solution of PDE\kern .3pt s}
\begin{figure}
\begin{center}
\vskip -7pt 

\includegraphics[trim=50 10 40 0, clip, scale=1]{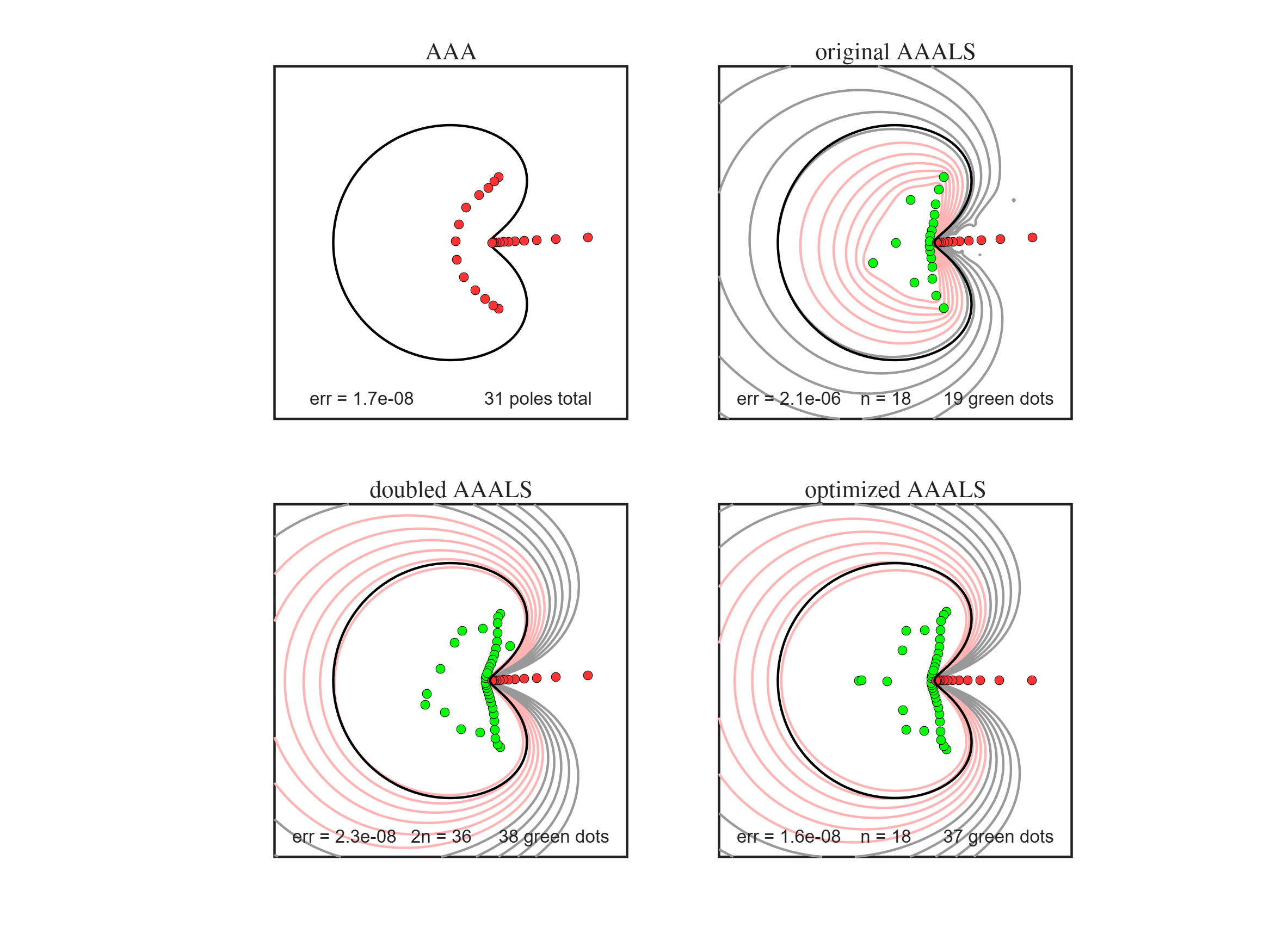}
\end{center}
\vskip -20pt 

\caption{\label{aaalsfig}Solution of the Laplace problem $(\ref{lapprob})$ with
$h(z) = (x^2+y^2)/4$ by the AAALS method.
With tolerance specified as $10^{-7}$, the real boundary data is fit by AAA, giving poles both
inside and outside the domain (first panel).  Poles inside $\Omega$ are discarded, and the boundary data are
fit in the basis of harmonic functions determined by just the exterior poles (second panel).
Several digits of accuracy are usually lost at this stage (\kern .5pt
here, about $2$), and there are just\/ $n+1$
points of interpolation of the true and the approximate analytic functions $w(z) = u(z) + iv(z)$ inside
$\Omega$.  By re-fitting the data with each simple pole doubled, the accuracy is restored
(third panel), but now the degree has been doubled.  The poles can then be adjusted so that
the same full accuracy is achieved with only $n$ poles, illustrating the ``factor of $2$'' difference
between the straight AAALS solution and the optimal solution (fourth panel).
Level curves of\/ $|r(z) -w(z)|$, from outside in, are at
$10^{-4}, 10^{-4.5},\dots,10^{-6}$ (gray) and
$10^{-6.5}, 10^{-7},\dots,10^{-9}$ (pink).}
\end{figure}

One of the remarkable applications of rational approximation, leading to
a striking appearance of the factor of~2 that was not noticed at first, is the
AAA-least squares (AAALS) method for numerical
solution of planar Laplace, Poisson, Stokes, Helmholtz, and conformal
mapping problems \cite[secs.\ 24--27]{acta}.
This is a version of the Method of Fundamental Solutions in which
AAA rational approximations are used to address the otherwise very
difficult challenge of where to place the singular points~\cite{barbet,fairw,hlw}.
The idea was introduced
by Stefano Costa in 2020~\cite{costa0,costa}.
Suppose, for example, we want to solve
\begin{equation}
\Delta u(z) = 0, ~ z\in\Omega, \quad u(z) = h(z), ~ z\in \Gamma,
\label{lapprob}
\end{equation}
where $\Delta$ is the Laplacian,
$\Omega$ is a Jordan domain with boundary $\Gamma$, and $h$ is a real
boundary data function.  The original method can be explained with reference to
the first row of Figure~\ref{aaalsfig}.
First, use AAA to approximate $h$ to tolerance $10^{-7}$ on $\Gamma$ by a complex rational 
function $r(z)$.  Being real on $\Gamma$, this function will not be analytic inside
or outside $\Gamma$, but will have poles (red dots in the figure) on both sides.  
Costa's proposal was simply to discard the poles in $\Omega$ and then use the poles
outside~$\Omega$ to define a basis of approximation of the Laplace problem solution $u(z)$.
For each pole~$\pi_k$ outside $\Omega$, we include both $\Re (1/(z-\pi_k))$ and
$\Im (1/(z-\pi_k))$ in the basis.  If there are $n$ poles, this gives a basis of dimension
$2n+1$ when a constant vector is included corresponding
to $a_0$ in (\ref{ratfun}).  Now, by a routine linear least-squares solve involving
a tall-skinny matrix---two columns for each pole and one row for each sample point on $\Gamma$---we
obtain an approximation to the solution $u(z)$ of (\ref{lapprob}).
The conjugate harmonic function $v(z)$ comes for
free, so we have obtained an approximation to the analytic function
$w(z)$ in $\Omega$ satisfying
\begin{equation}
w(z) = u(z) + iv(z), \quad \Re (w(z)) = u(z),
\label{analfun}
\end{equation}
with $\Im(w(z_c))$ set to $0$ at a fixed point $z_c\in\Omega$ for normalization.

We were not in the habit of plotting green dots when \cite{costa0} and \cite{costa} were
written, but they are plotted in Figure~\ref{aaalsfig}, and the second panel reveals
that there are only $n+1$ of them.  (These plots show errors in
the analytic function $w$ of (\ref{analfun}).)
This suggests that not all the possible accuracy is being attained.
Before explaining what has gone wrong, let us look at a successful resolution of the difficulty
in the second row of the figure.
If each simple pole of the AAALS approximation is replaced by a double pole, so
that the basis is doubled in size, then a least-squares fit to the
boundary data $h$ computed in the usual fashion often recovers
the specified accuracy (third panel),
with about $2n+1$ interpolation points in $\Omega$---in this case actually $2n+2$.
As shown by Xu~\cite{xut},
the information in the computed coefficients of these doubled poles
can then be used in a manner related to Gauss--Newton iteration to
adjust the positions of the poles toward true optimality.  In the
end, in typical cases, one ends up an approximation of the solution
of (\ref{lapprob}) to near-optimal accuracy with just the original
number $n$ of poles, with $2n+1$ interpolation
points in $\Omega$ (fourth panel).

\begin{figure}
\begin{center}
\vskip 2pt 

\includegraphics[trim=20 185 30 8, clip, scale=.97]{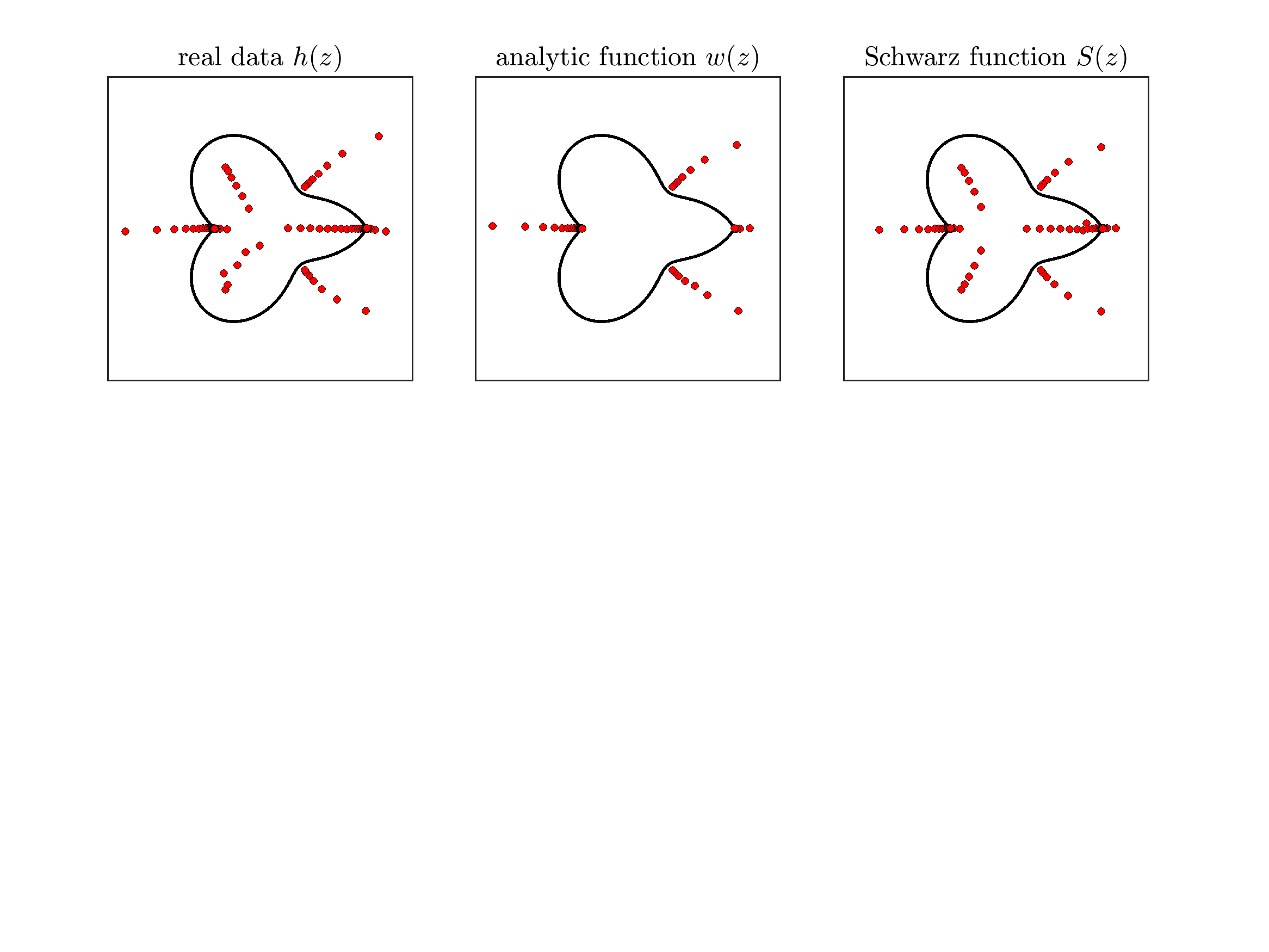}
\end{center}
\caption{\label{threeplotsfig}Poles, all quite similar in the crucial exterior region,
of AAA approximations to
three different functions on a curve $\Gamma$. The AAALS method begins by
AAA-approximating the real boundary data function\/
$h(z)$ of\/ $(\ref{lapprob})$ on $\Gamma$, obtaining poles both inside and outside the
curve (left panel).  The poles outside are quite close to those
of an AAA-approximation of the function $w(z)$ of\/ $(\ref{analfun})$ that needs to be computed to
solve the Laplace problem (middle panel)---just different enough that a factor of\/~$2$ may be lost.
The reason the sets of poles approximately agree is that 
in many cases both are
dominated by the geometry of the problem, as is revealed by both of them approximately matching
the poles of an AAA-approximation of the Schwarz function $S(z)$ for this curve (right panel).}
\end{figure}

What is going on?
As usual, the poles in panels 2--4 of Figure~\ref{aaalsfig} all appear
to the eye to lie
in about the same positions.  However,
there are small discrepancies that make a significant difference.  
The origin of the discrepancies is that the poles of the 
upper row of the figure
are obtained by approximation to the function $h$ of (\ref{lapprob}) specifying the
boundary data, but it is the function $w$ of (\ref{analfun})
that needs to be approximated.  This is an entirely
different function, for $w$ is analytic in $\Omega$ and $h$ is not, while
$h$ is real on $\Gamma$ and $w$ is not.
Now a priori, one might imagine that a good set of poles for approximating~$h$
should have no value for approximating $w$.  In truth, however, these
poles are very good, loosely speaking good up to a factor
of~2, and Figure~\ref{threeplotsfig} summarizes the reason for this
as we currently understand it.
The reason is that the geometry of the domain tends to dominate the branch structures of
both $h$ and $w$, making the two branch structures quite
similar, so that
poles introduced for approximating $h$ are good for
approximating $w$ too.  This interpretation is confirmed by the similar
pole positions in the third image of the figure, obtained by AAA-approximating
the Schwarz function $S$ for the given curve~\cite{schwarz}, which has
no connection at all to the boundary data of (\ref{lapprob}).

We hope to present details of the theory just outlined, and the optimized AAALS method,
in a future paper.
The idea of pole doubling originates with an unpublished memo
of mine in January 2024, and the idea of iteratively improving such
approximants to near-optimality, though with different details, originates
in an unpublished memo of Stefano Costa in July 2025.

\begin{figure}
\vskip -3pt
\begin{center}
\includegraphics[trim=60 168 215 20, clip, scale=1.4]{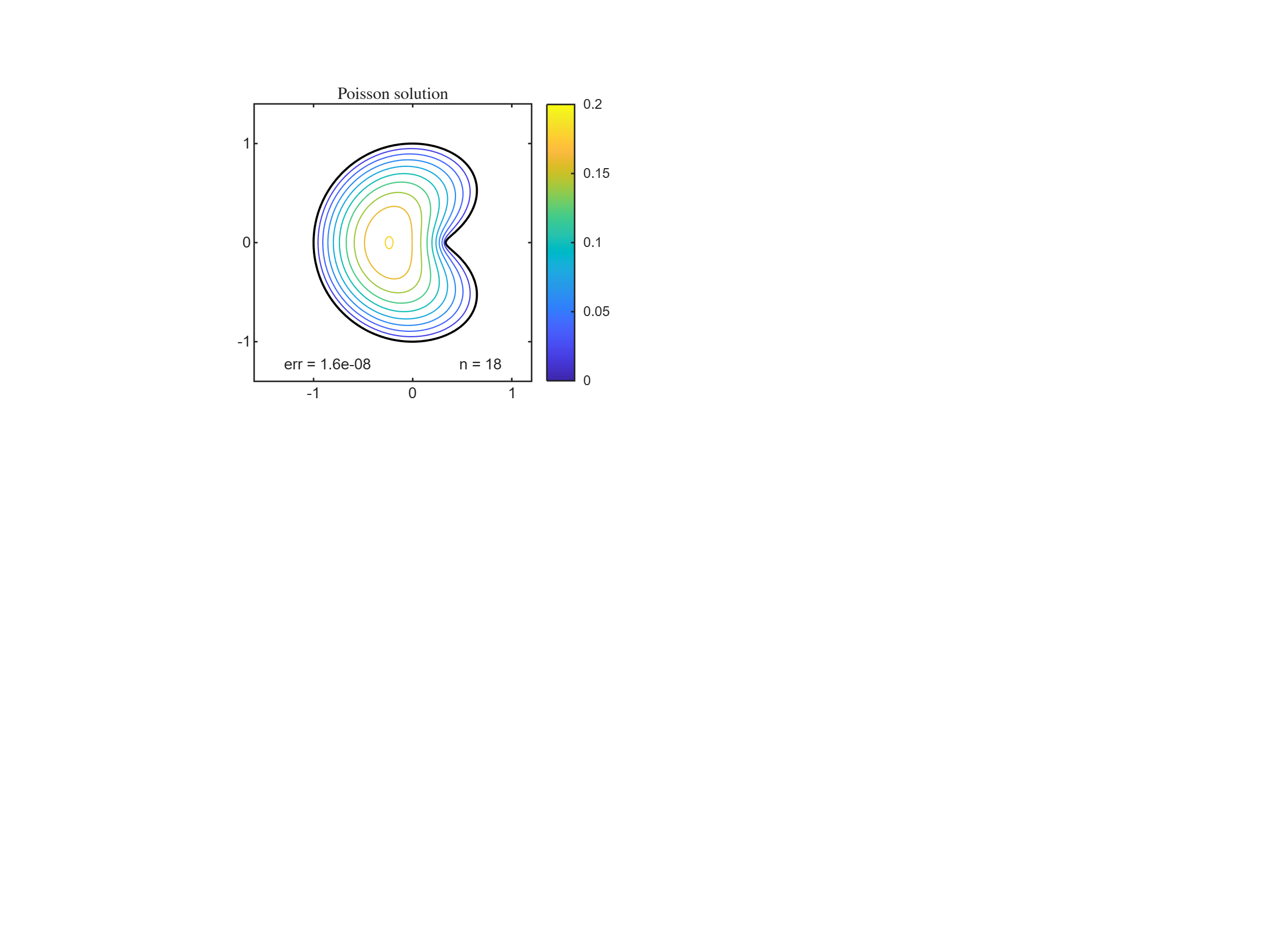}
\end{center}
\vskip -20pt 

\caption{\label{poissonfig}From a Laplace solution by the AAALS method as described in
Figure~$\ref{aaalsfig}$, we readily derive a solution to the Poisson problem
$-\Delta u(z) = 1$ with boundary data $u=0$ on the same domain.  Here $8$-digit accuracy is obtained
by a representation of\/ $u$ as the real part of a rational function with $18$ poles,
hence\/ $37$ real parameters all told.  A representation of this solution by
the real part of a polynomial would require a degree in the thousands for
the same accuracy\/ {\rm \cite{convex}}.}
\end{figure}

Let us return to the Laplace problem of Figure~\ref{aaalsfig}.
We chose the boundary function $h(z) = (x^2+y^2)/4$ for this experiment,
with $z=x+iy$ as always, because its Laplacian
is the constant $1$.  This means that by subtracting off $h$, we can
convert the canonical Poisson problem $-\Delta
u = 1$ on $\Omega$ with boundary condition $u=0$ to a Laplace problem.
The Poisson solution is illustrated in Figure~\ref{poissonfig}.

The speed and accuracy of the AAALS method can be remarkable.  In the example
of Figure~\ref{poissonfig},
a solution accurate to 8 digits has been found in one second of laptop time,
and since the computed solution is just the real part of a degree $18$ rational function,
each point evaluation takes only about $0.1$ microseconds.
A systematic theory of AAALS has not yet been developed, but five years
of experience by many authors have shown that it is 
practical method of computing near-optimal solutions of a wide variety of problems on
domains both smooth or with corners.
Extensions to the Stokes equation can be found in~\cite{yidan2,xpw,yidan}, and applications to
the Helmholtz equation are getting underway~\cite{costahelm}.
Multiply connected domains are treated, among other
places, in \cite{baddoohin,harrisp,mckeeburns,xpw}.

\section{Computational implications}
This paper is mainly about how numerical methods can make use of rational
approximations, not about how to compute them.
(See the Appendix for remarks about how the figures were generated.)
Nevertheless, the factor of 2 has implications for computation of approximations.
This section attempts to summarize some of the implications 
that seem apparent now.  It is likely that greater
clarity will emerge in the future.

{\em Sensitivity to pole locations.}
A theme of this paper has been that very small 
perturbations of poles may seriously degrade the accuracy of 
rational approximations.
It seems likely that this effect may be a reason why, over the
years, approximation algorithms involving explicit computation with poles
have faced challenges.   For example,
computation with poles is a part of
IRKA/TF-IRKA/MIRIAm~\cite{irka,miriam,irka0}, Vector Fitting~\cite{vf}, Iterated Rational
Fitting~\cite{hlw}, and RKFIT~\cite{rkfit}, and
these algorithms sometimes have difficulty finding good enough initial
guesses for successful convergence.
The unusual reliability of the AAA method~\cite{aaa}
is presumably related to the fact that it doesn't iterate on poles,
but optimizes a barycentric representation and only computes poles
at the end, once the optimization is finished.  
The Thiele Continued Fractions method of Salazar Celis and
Driscoll~\cite{driscoll,tcf} appears to be similarly reliable, and is
also a greedy method that does not iterate on pole locations.

\begin{figure}
\begin{center}
\includegraphics[trim=10 10 20 8, clip, scale=.82]{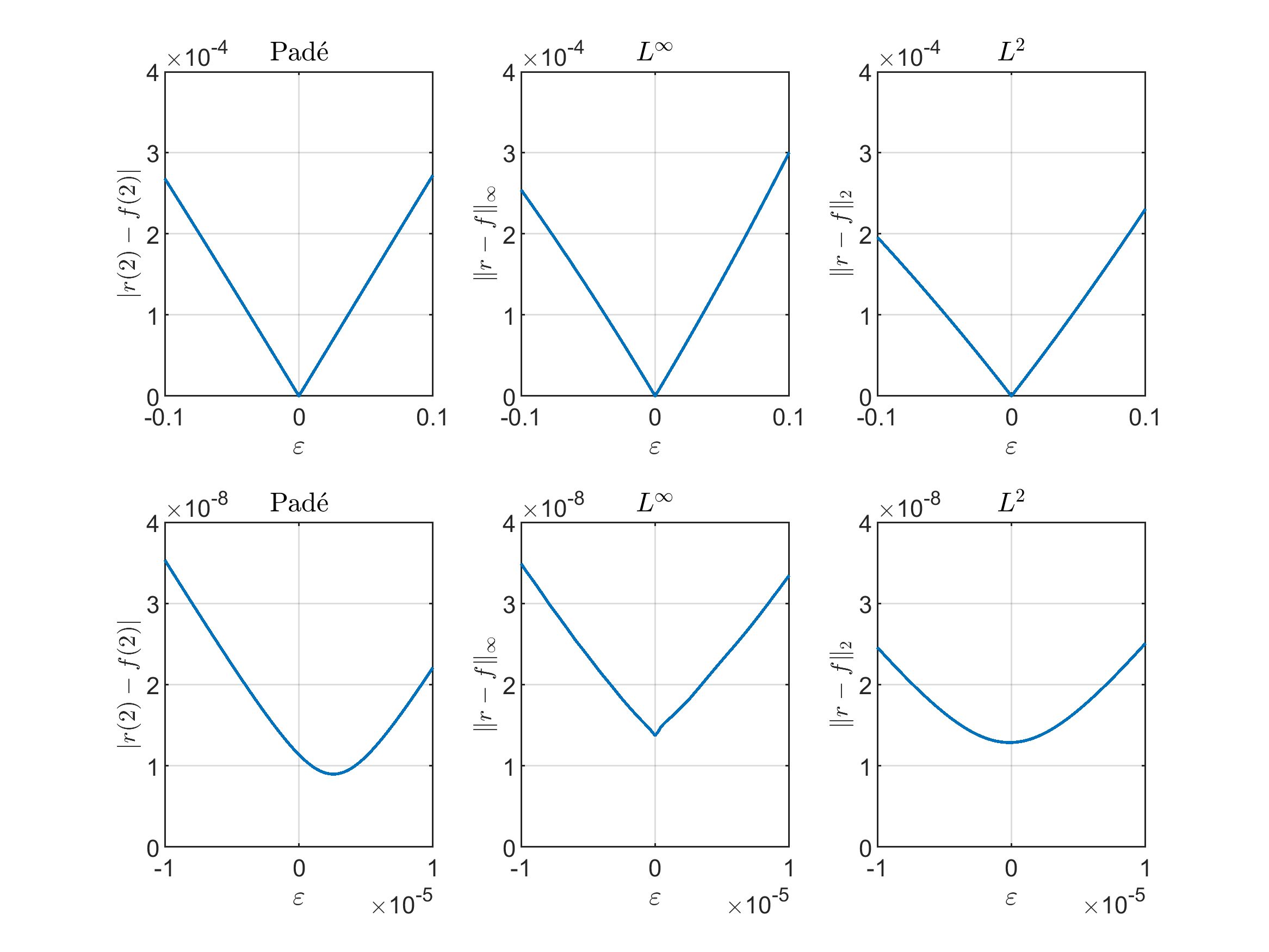}
\end{center}
\vskip -4pt

\caption{\label{linplotsfig}Dependence of the approximation error on the
perturbation scale $\varepsilon$ in the Pad\'e, $L^\infty$, and\/ $L^2$ examples
of Figures $1$, $3$, and $4$.\ \ The Pad\'e error is measured at a single point $z=2$ on the
square $[-2,2\kern .3pt]\times[-2,2\kern .3pt]$, and the $L^\infty$ and $L^2$ errors are
measured by the maximum and root-mean-square errors on that square, respectively.
Mathematically, the $L^\infty$ curve has a discontinuous derivative
at\/ $\varepsilon=0$ whereas the other curves are smooth (second row, very
small-scale perturbations), but
all the curves are V-shaped for $\varepsilon \gg 10^{-5}$ (first row, larger 
perturbations).}
\end{figure}

{\em Nonsmoothness of the optimization landscape.}
It was noted in section 4
that $L^\infty$ and $L^2$ rational approximations are
often not much different in practice.  This might seem puzzling, since
one expects the $L^2$ error to be a smooth function of parameters, locally
parabolic near a minimum, whereas the $L^\infty$ error is nonsmooth. 
However, the developments of this paper suggest that in practice,
$L^2$ and $L^\infty$ errors are not very different.
To illustrate, Figure~\ref{linplotsfig} plots errors as functions of perturbation
scales for the Pad\'e, $L^\infty$, and $L^2$ experiments of 
Figures \ref{padefig}, \ref{bestfig}, and \ref{L2bestfig}.
The curves suggest that the smoothness of the $L^2$ norm may apply on
such a local scale that it may not matter very much for algorithms.

{\em Ill-conditioning of the optimization landscape.}
If the slope of the V in Figure~\ref{linplotsfig}
were similar in all directions, the nonsmoothness might not matter very
much, but in fact, the dependence on
direction can be pronounced, and ill-conditioning of this kind
is a well-known challenge to algorithms.  This effect can be seen in
our experiments.  For one example, consider the first panels
of Figures~\ref{bestfig}, \ref{L2bestfig}, and \ref{aaafig}.
The errors in all three cases are at the $10^{-8}$ level,
yet the $L^\infty$ and $L^2$ pole positions differ from each other by a magnitude
of about $0.005$, and they both differ from the AAA poles by a
magnitude of about $0.04$.  From the final panels of these figures,
we can see that random pole perturbations of these scales would
result in a loss of about three digits of accuracy.  This it is
clear that for this experiment, the V-shape is on the order of 1000 times
steeper in some directions than others.
For another example, consider that the AAA code used for our
examples does not impose real-symmetry in problems where
this would be mathematically possible~\cite[p.~465]{acta}.  
A consequence is sometimes a large perturbation of
poles from their optimal positions, and in Figure~\ref{aaalsfig},
for example, the perturbations are large
enough to be apparent to the eye.
Yet the effect of this departure from optimality
on the error norm is negligible.

{\em Iteration after AAA initial guess.}  AAA approximation often does
such a good job of finding near-optimal poles that it can be used to 
initialize other algorithms.  Various authors have made use of this
technique, and it connects with the factor of 2 by way of
the method of ``pole doubling'' described in the last section.  In that
section, we saw that doubling of poles would often improve an approximation,
whereupon another AAA step could adjust the pole positions to make them
closer to optimal.  Xu has explored the procedure of iterating this idea,
which in the $L^2$ context is related to the Gauss--Newton iteration and 
to the linear-nonlinear separation method known as VARPRO
(variable projection)~\cite{varpro,hok}.
The principle is that {\em if doubling a set of poles
doesn't improve an approximation, then perturbing those poles won't improve
the approximation either, so we are at a local minimum\/} (more precisely a
stationary point).
Exploration of methods of this kind for computing both $L^2$ and $L^\infty$ best 
approximations is underway~\cite{xut}.

\section{Discussion}

The difference between $n+1$ and $2n+1$ interpolation points
is a unifying theme in applications of rational functions across numerical analysis,
including approximation, quadrature, and expansion methods
for solution of PDE\kern .3pt s.\ \ Indeed, several of the figures of this paper
look rather alike at a superficial glance, yet they illustrate these three
quite different classes of problems, which are not usually discussed together.

Does a factor of 2 matter in practice?  If just efficiency of approximation
is at issue, for example in data compression or solution of a PDE, then the
answer is presumably yes in some applications and no in others.  However, approximations
also have the additional role of extracting information about the target function, such
as the nature and location of its singularities or its values at points off
from the approximation domain, and here the factor of 2 may take on special
importance
since it means closeness to optimality.

Perhaps it is worth stating explicitly that the factor of 2
difference between some rational approximations and others has
nothing to do with the difference between polynomials and rational
functions, which might on the surface appear to be related since a
degree $n$ polynomial is determined by $n+1$ parameters whereas for a
degree $n$ rational function it is $2n+1$.  The advantage of rational
functions over polynomials is sometimes far greater than a constant
factor, notably in problems involving singularities~\cite{newman}
or nonconvex domains~\cite{convex}.
This is why methods based on rational functions are
so important in numerical analysis~\cite{acta}.

There are further applications of rational approximation
that would be interesting to explore from the point of view of
``green dots.''  One is lightning approximation, a method of
placing poles a priori near singularities that has proved very
effective~\cite{lightning,lightningh} and is normally not optimal
but may become so after the addition of a low-degree polynomial~\cite{hht}.
How many points
of interpolation do such approximations have, and where are they
located?  Another is the problem of removal of ``bad poles'' from
rational approximations, that is, poles in unwanted regions of the
complex plane such as within the interval for real approximation on
an interval or in the right half-plane when stability requires poles
in the left half-plane.   If AAA or another approximation algorithm
puts a pole where one doesn't want one, a common practice is to
simply remove that pole and refit the data in the other, acceptable
poles.  Are there situations where one pays an unexpected factor-of-2 price
in doing this, a price that might be diminished by iterative adjustment
of the poles that are retained?

\section*{Appendix.  Numerical methods}
All computations were carried out in Matlab
in IEEE 16-digit arithmetic apart from the use of Advanpix extended
precision for the linear algebra of Figures~\ref{padefig}--\ref{padepertfig}~\cite{advan}.
The AAA algorithm in its Chebfun {\tt aaa.m} implementation
played a role not just in Figures~\ref{aaafig} and~\ref{aaalsfig} but also
in computing green dots in all the plots, estimating these as zeros of
a rational approximation to the difference between an approximation $r$ and its
target; in the periodic case of Figure~\ref{trapfig}, {\tt aaa} gives
way to {\tt aaatrig}~\cite{baddoo}.  The nonlinear best $L^\infty$ approximations of Figure~\ref{bestfig} (first
panel) and Figure~\ref{aaafig} (first row) were computed
by the AAA-Lawson method~\cite{aaaL}.
The other panels of Figure~\ref{bestfig} present linear best $L^\infty$ approximations with
preassigned poles calculated by the original linear Lawson
iteration (iteratively reweighted least-squares)~\cite{lawson}.
The nonlinear best $L^2$ approximation on the square in the first
panel of Figure~\ref{L2bestfig} was
computed by Xu's pole-doubling iteration mentioned in section~9 \cite{xut}, 
and the linear $L^2$ approximations of the other panels are a matter of routine
linear algebra.  (Here and throughout our computations,
simple discretizations of $\Gamma$ suffice since there are no
singularities on $\Gamma$ and we are not attempting to compute best approximations to
high relative accuracy.)
Figures~\ref{gaussfig} and~\ref{trapfig} just require linear algebra along with the
AAA green dots calculation.  Figure~\ref{aaalsfig}, on AAALS solution of a Laplace
problem, starts from Costa's original method~\cite{costa0,costa}, doubles the poles
as described in~\cite{acta}, and optimizes them again with iterative
pole-doubling~\cite{xut}.
The ``exact'' solution needed for defining green dots and error contours is
computed by AAALS with tolerance $10^{-13}$ instead of $10^{-7}$.

\section*{Acknowledgments}
Good friends and colleagues have been a part of this work, and
I will mention a few particularly important ones by section.
Martin Gutknecht, Andrei Mart\'inez-Finkelshtein, and Maxim Yattselev taught me fundamentals of
the analysis of Pad\'e and other rational approximations (\S\S 2,3).
Mike Ackermann, Laurent Baratchart, Tobi Breiten,
Serkan Gugercin, Sean Reiter, and Tony
Xu taught me about $L^2$ best approximation theory and computation (\S 4).
Yuji Nakatsukasa has been my
long-time collaborator on AAA approximation (\S 5).
Andrew Horning and Andr\'e Weideman worked with me to sort out the mathematics
of quadrature formulas as rational approximations and associated factor-of-2
effects like the Clenshaw--Curtis ``kink phenomenon.'' Anthony Austin was my
collaborator on perturbed quadrature nodes, and Gentian 
Zavalani has made fascinating recent contributions (\S\S 6,7); thanks also
to Alex Townsend.
Stefano Costa, the inventor of AAA-least squares, has originated many of the
best ideas in this area over the years, and I have also benefited from
the help of Abi Gopal, Sam Harris, Sam Hocking, Tony Xu, and Yidan Xue (\S 8).

AI was not used in this work except to check for errors after the paper
was written and in pointing me to reference~\cite{muhl}.

\indent~~\par

\end{document}